\documentclass[11pt,a4paper]{article}
\usepackage[a4paper,margin=27mm,headheight=15pt]{geometry}
\usepackage{amsmath,amssymb,amsthm,mathtools}
\usepackage{booktabs,array,enumitem,xcolor,fancyhdr}
\usepackage{tikz,pgfplots}
\pgfplotsset{compat=1.18}
\usepackage[hidelinks]{hyperref}
\newcommand{\supplementlocation}{\url{https://github.com/yxxxx-r/integer-tiling-probabilities-general}}
\newcommand{\Z}{\mathbb Z}
\newcommand{\Q}{\mathbb Q}

\newcommand{\fall}[2]{(#1)_{\underline{#2}}}
\DeclareMathOperator{\lcm}{lcm}

\theoremstyle{plain}
\newtheorem{theorem}{Theorem}[section]
\newtheorem{lemma}[theorem]{Lemma}
\newtheorem{proposition}[theorem]{Proposition}
\newtheorem{corollary}[theorem]{Corollary}
\theoremstyle{definition}

\newtheorem{example}[theorem]{Example}

\setlist{nosep,leftmargin=2em}
\allowdisplaybreaks[2]
\makeatletter
\ExplSyntaxOn
\seq_new:N \g_manuscript_authors_seq
\tl_new:N \g_manuscript_addresses_tl
\RenewDocumentCommand \author { O{} m }
  { \seq_gput_right:Nn \g_manuscript_authors_seq { \MakeUppercase{#2} } }
\cs_set:Npn \@author
  { \normalfont\footnotesize \seq_use:Nnnn \g_manuscript_authors_seq {~AND~} {,~} {,~AND~} }
\NewDocumentCommand \address { O{} m }
  { \tl_gput_right:Nn \g_manuscript_addresses_tl
      { \par\addvspace{.6\baselineskip}\noindent\hspace*{1em}
        \tl_if_blank:nF {#1} { (#1)~ }\textsc{#2}\par\nobreak } }
\NewDocumentCommand \email { m }
  { \tl_gput_right:Nn \g_manuscript_addresses_tl
      { \noindent\hspace*{1em}\textit{Email~address:}~
        \href{mailto:#1}{\texttt{\detokenize{#1}}}\par } }
\AtEndDocument
  { \par\vbox { \footnotesize\setlength{\parskip}{0pt}
      \tl_use:N \g_manuscript_addresses_tl } }
\ExplSyntaxOff
\newcommand{\manuscripttitlenote}[1]{%
  \begingroup
  \long\def\@makefntext##1{\noindent\hspace*{1em}##1}%
  \footnotetext[0]{#1}%
  \endgroup}
\renewcommand{\thanks}[1]{\g@addto@macro\@thanks{\manuscripttitlenote{#1}}}
\newcommand{\keywords}[1]{\thanks{\textit{Key words and phrases.} #1}}
\makeatother

\hypersetup{pdftitle={Exact Tiling Probabilities for Arbitrary Cardinalities}}
\title{Exact Tiling Probabilities\\for Arbitrary Cardinalities}
\hypersetup{pdfkeywords={Translational tilings of the integers; natural density; cyclotomic polynomials; Coven-Meyerowitz conditions; set partitions; Haar probability; least prime factor}}
\hypersetup{pdfauthor={Xianyang Xu, Wenchuan Hu, Chao Wang, Erxiao Wang, Fuhai Zhu}}
\author[X. Xu]{Xianyang Xu}
\address[Xianyang Xu]{Zhejiang Normal University}
\email{xxy123456@zjnu.edu.cn}
\author[W. Hu]{Wenchuan Hu}
\address[Wenchuan Hu]{Sichuan University}
\email{wenchuan@scu.edu.cn}
\author[C. Wang]{Chao Wang}
\address[Chao Wang]{Nankai University}
\email{wangchao@nankai.edu.cn}
\author[E. Wang]{Erxiao Wang}
\address[Erxiao Wang]{Zhejiang Normal University}
\email{wang.eric@zjnu.edu.cn}
\author[F. Zhu]{Fuhai Zhu}
\address[Fuhai Zhu]{Nanjing University}
\email{zhufuhai@nju.edu.cn}
\thanks{Erxiao Wang is the corresponding author. Research was supported by
the National Natural Science Foundation of China (NSFC-RGC 12361161603).}
\date{}
\begin{document}
\maketitle
\vspace{-1em}
\begin{abstract}
Choose an $m$-element subset of a long integer interval uniformly
at random. For every fixed $m\ge2$ we give a finite formula for
the limiting probability that the set tiles the integers by
translation. The limit is rational. We count sets satisfying
the Coven--Meyerowitz conditions directly and use the necessity
of (T2) from recent preprints to identify them with all integer
tiles. With three or more distinct prime factors, different
pairs of points may require different primes to separate them.
We encode these choices by disjoint boxes and obtain a counting
polynomial. For $m\ge5$ the second-order error has a nondegenerate
limiting distribution as the interval length varies. We also
determine how the least prime factor controls the proportion of
tiles without an arithmetic progression complement.
\end{abstract}

\section{Introduction}
A finite set $A\subset\Z$ tiles the integers if $A\oplus B=\Z$
for some $B\subset\Z$, so that every integer has a unique
representation $a+b$ with $a\in A$ and $b\in B$. For $W\ge m\ge2$
let $[W]=\{0,\ldots,W-1\}$ and put
\begin{equation}
 P_m(W)=\frac{\#\{A\subseteq[W]:|A|=m,\ A\text{ tiles }\Z\}}{\binom Wm},
 \qquad \delta_m=\lim_{W\to\infty}P_m(W).
 \label{eq:window-probability}
\end{equation}
We count distinct translates separately. A complete residue system
modulo $m$ tiles with complement $m\Z$. The limiting probability
of this construction is $B_m=m!/m^m$. How much does it miss?

The first size with three distinct prime factors is $30=2\cdot3\cdot5$.
Our formula gives
\[
 B_{30}\approx 1.2883160975\times10^{-12},\qquad
 \delta_{30}\approx 1.2883554154\times10^{-12}.
\]
The first five significant digits coincide. In lowest terms the
denominator of $B_{30}$ has $25$ digits, whereas $\delta_{30}$
has a $234$-digit numerator and a $246$-digit denominator.
The difference is small. Among thirty-point tiles in a long
interval, only about one in $32\,768$ has no arithmetic progression
complement. We compute $\delta_{30}$ in
Section~\ref{sec:thirty-example} and give the full fraction
in Appendix~\ref{app:computations}, equation~\eqref{eq:delta-thirty-exact}.

What makes thirty points different? With at most two prime
divisors one can count by repeatedly splitting a set into residue
classes~\cite{CompanionI}. Whenever both first levels are missing,
all points have a common first digit in one direction. In
Example~\ref{ex:three-primes} the thirty points modulo $900$
vary in all three first digits. Yet each pair is separated at
a prescribed digit in at least one direction. Our count allows
the separating prime to change from pair to pair.

For comparison, the residue construction can be counted without
any factorization of $m$. If $W=am+r$ with $0\le r<m$, it gives
$(a+1)^r a^{m-r}$ sets. This is the $k=m$ term of
\cite[Proposition~3.1]{GLT2026} with $n=W$. After division by
$\binom Wm$ it tends to $B_m$. Such tiles dominate the sum over
all sizes studied in \cite{BKT2026,GLT2026}.

For each fixed $m$ we count the sets satisfying the
Coven--Meyerowitz conditions and prove that their limiting
probability is rational. The characterization below identifies
this probability with $\delta_m$. We then ask how the endpoint
of the interval affects the error and how the smallest prime
factor of $m$ controls the excess over $B_m$.

\subsection*{The cyclotomic input}
Let $\Phi_s$ be the $s$th cyclotomic polynomial. For a finite $A\subset\{0,1,2,\ldots\}$ put
$A(X)=\sum_{a\in A}X^a$. Translating $A$ multiplies $A(X)$ by a power of $X$ and does not
change its cyclotomic divisors, so we may always assume $A\subset\{0,1,2,\ldots\}$.
Let $S_A$ be the set of prime powers $s$ with $\Phi_s\mid A(X)$. Coven and Meyerowitz
\cite{CM99} introduced the conditions
\begin{itemize}
 \item[(T1)] $A(1)=\prod_{s\in S_A}\Phi_s(1)$;
 \item[(T2)] if $s_1,\ldots,s_k\in S_A$ are powers of distinct primes, then
 $\Phi_{s_1\cdots s_k}\mid A(X)$.
\end{itemize}
They proved that (T1) and (T2) together imply that $A$ tiles $\Z$, that every finite tile
satisfies (T1), and that every finite tile satisfies (T2) when $|A|$ has at most two distinct prime
factors \cite[Theorems~A, B1 and B2]{CM99}. Tiles of prime-power size had been characterized
earlier by Newman \cite{Newman77}. For three distinct primes, {\L}aba and Londner proved (T2) for
tilings of period $(pqr)^2$, first for odd $p,q,r$ \cite{LabaLondner2023} and then without
the parity restriction \cite{LabaLondner2025}. For arbitrary
cardinalities we use the necessity of (T2) from the preprints
of Li et al.\ \cite[Theorem~1.1]{LiEtAl2026} and Prajapati
\cite[Theorem~1]{Prajapati2026}. Either proof supplies the same input.
We state the characterization in terms of the levels to be counted.

\begin{theorem}[\cite{CM99,LiEtAl2026,Prajapati2026}]\label{thm:characterization}
Let $|A|=m=\prod_{p\in\mathcal P}p^{\alpha_p}$, where $\mathcal P$ is a nonempty finite set of primes
and all $\alpha_p\ge1$.
Then $A$ tiles $\Z$ if and only if for every $p\in\mathcal P$ there is a set $I_p$ of
$\alpha_p$ positive integers such that
\begin{equation}
 \Phi_{\prod_{p\in H}p^{a_p}}(X)\mid A(X)
 \quad\text{for every }\varnothing\ne H\subseteq\mathcal P
 \text{ and every choice }a_p\in I_p\ (p\in H).
 \label{eq:structure}
\end{equation}
\end{theorem}
The conditions in \eqref{eq:structure} with $|H|=1$ say that $\Phi_{p^a}\mid A(X)$ for
$a\in I_p$, and we call the elements of $I_p$ the \emph{selected $p$-levels} of $A$. The
conditions with $|H|\ge2$ are the \emph{mixed conditions}. If \eqref{eq:structure} holds,
Lemma~\ref{lem:capacity} below shows that $I_p$ is the set of all $a\ge1$ with
$\Phi_{p^a}\mid A(X)$ and that $\Phi_{\ell^a}\nmid A(X)$ for primes $\ell\notin\mathcal P$.
Thus \eqref{eq:structure} is equivalent to (T1) and (T2).

We call \eqref{eq:structure}, for some choice of the sets $I_p$, the \emph{CM condition}.
The corresponding probability for a uniform $m$-element subset of
$\{0,\ldots,W-1\}$ is denoted by $P_m^{\mathrm{CM}}(W)$.
Our enumeration and the estimates for $P_m^{\mathrm{CM}}(W)$
use the displayed divisibilities directly. Theorem~\ref{thm:characterization}
identifies $P_m^{\mathrm{CM}}(W)$ with $P_m(W)$. Only this passage
from arbitrary tiles to the specified class needs the general
necessity result. The same convention applies to counts in a
finite cyclic group, by lifting a factorization to $\Z$.

We compute the limit in a model with infinitely many digits. Choose $m$ labelled points
independently from Haar probability measure on $\prod_{p\in\mathcal P}\Z_p$, where $\Z_p$ is
the ring of $p$-adic integers; equivalently, each point receives independent uniform base-$p$
digits for every $p\in\mathcal P$. We refer to the base-$p$ digits as the digits in
\emph{direction} $p$. Let $d_m$ be the probability that for some list $S$ of selected levels
the residues modulo $n(S)=\prod_p p^{\max I_p}$ satisfy \eqref{eq:structure}
with this list. Each of these countably many events uses finitely many digits.

\subsection{Results}
For selected levels $I_p=\{a_{p,1}<\cdots<a_{p,\alpha_p}\}$ put $a_{p,0}=0$, and let
$g_{p,i}=a_{p,i}-a_{p,i-1}-1$ count the unselected levels preceding the $i$th selected level in direction $p$. Write $J=\{(p,i):p\in\mathcal P,\ 1\le i\le\alpha_p\}$ and $d_{p,i}=m/p^{\alpha_p-i+1}$.

\begin{theorem}\label{thm:main}
Let $m\ge2$. There is a polynomial with integer coefficients
\[
 C_m(\boldsymbol X)=\sum_{\boldsymbol u}A_{\boldsymbol u}
                      \prod_{(p,i)\in J}X_{p,i}^{u_{p,i}},
 \qquad 1\le u_{p,i}\le d_{p,i}<m,
\]
with the following property. For every choice of selected levels, the value of $C_m$ at
$X_{p,i}=p^{g_{p,i}}$ is the number of $m$-element subsets of $\Z/n\Z$,
$n=\prod_p p^{a_{p,\alpha_p}}$, that satisfy \eqref{eq:structure} with these levels.
Moreover
\begin{equation}
 d_m=B_m\sum_{\boldsymbol u}A_{\boldsymbol u}
                   \prod_{(p,i)\in J}(1-p^{u_{p,i}-m})^{-1}\in\Q,
 \label{eq:main-probability}
\end{equation}
and $P_m^{\mathrm{CM}}(W)\to d_m$ as $W\to\infty$.
By Theorem~\ref{thm:characterization} this gives $\delta_m=d_m$.
\end{theorem}

For squarefree $m=p_1\cdots p_k$, the polynomial $C_m$ has one variable
$X_j=X_{p_j,1}$ for each prime $p_j$. With $A_{u_1,\ldots,u_k}$ denoting the
coefficient of $X_1^{u_1}\cdots X_k^{u_k}$, \eqref{eq:main-probability} and
$\prod_{j=1}^k p_j^m=m^m$ give
\[
 \delta_m=m!\sum_{u_1=1}^{m/p_1}\cdots\sum_{u_k=1}^{m/p_k}
 \frac{A_{u_1,\ldots,u_k}}{\prod_{j=1}^k(p_j^m-p_j^{u_j})}.
\]

\paragraph{Three ways to count.}
Each point prescribes one digit for each selected level. The
prescriptions cut out a box of measure $1/m$. A pair of boxes is
disjoint precisely when two prescriptions for the same digit conflict.
For distinct residues this test also follows from Sands' divisor
exclusion~\cite{Sands79}, as stated in
\cite[Theorem~2.5]{LabaLondner2022}. Bruce and {\L}aba
\cite[Lemma~12]{BruceLaba2024} give the squarefree case with all
levels equal to two. Keeping track of the conflicting digits makes
it possible to count every configuration just once, even when
several primes separate the same pair.

If one needs the polynomial itself, grouping equal words gives its
expansion in falling factorials (Section~\ref{sec:classification}).
If one needs only the probability, the successive refinements of
the digit partitions give a finite sum of nonnegative weights
(Section~\ref{sec:haar}). Finally, inclusion--exclusion over
pairs gives a graph formula in ordinary monomials
(Section~\ref{sec:graphs}). It provides a useful independent check
at small sizes. At $m=30$ we compare our count modulo $900$ with
the enumerations of Lanzarotto~\cite{Lanzarotto2022} and Tan and
Zhang~\cite{TZ2026}, then sum over all levels to find $\delta_{30}$.

\paragraph{The endpoint of the interval.}
When $W$ is a multiple of a given modulus, its classes have equal
lengths. Otherwise some have one extra representative. Translation
invariance cancels the linear change in the count. For $m\ge5$
the quadratic change survives as a continuous function of the
residues of $W$ at all powers of the primes dividing $m$.
Theorem~\ref{thm:allwindows} describes all its subsequential limits
and its distribution over window lengths. The exceptional sizes
$m=3,4$ require a logarithmic normalization. Their limit intervals
are determined in \cite[Theorem~1.5]{CompanionI}.

\paragraph{The least prime factor.}
An arithmetic progression complement has step $m$. To measure
the contribution from the remaining tiles put
\[
 R_m=\frac{d_m}{B_m}-1.
\]
By Theorem~\ref{thm:main}, $R_m$ is the limiting ratio of the number of $m$-element
tiles without an arithmetic progression complement to the number with one. The arithmetic estimates below
follow from the CM counting formula. Write $P^-(m)$ for the least prime factor of $m$.

For $p=P^-(m)$ the final gap in the $p$-direction gives the
largest single contribution. Keeping one nonempty gap at a time
gives a lower bound. Allowing all gaps to vary independently gives
an upper bound. The two yield
\[
 T_p(m)\le R_m\le\frac{11}{7}T_p(m),\qquad
 T_p(m)=\frac1{p^{m-m/p}-1},\qquad R_m\sim T_p(m)
\]
uniformly as $m\to\infty$. The constant $11/7$ is attained at
$m=4$. For odd $m$ the best upper factor is $7289/6560$, attained
at $m=9$. Every odd size $m\ge3$ is a strict local minimum and every
even size $m\ge4$ a strict local maximum. Section~\ref{sec:values} illustrates
these estimates with exact values and rational enclosures through
$m=1000$.

\section{Selected levels and a common complement}
\label{sec:levels}

Throughout, $m=\prod_{p\in\mathcal P}p^{\alpha_p}\ge2$ and
$J=\{(p,i):p\in\mathcal P,\ 1\le i\le\alpha_p\}$. The $a$th base-$p$ digit of an integer
or $p$-adic integer is the coefficient of $p^{a-1}$, and for a polynomial $U(X)$ we call
$a\ge1$ a \emph{selected $p$-level} of $U$ if $\Phi_{p^a}\mid U(X)$. We extend the selected-level description and common complement
of \cite[Section~2]{CompanionI} to an arbitrary finite set $\mathcal P$.

For a prime $p$ and a positive integer $n$, write $v_p(n)$ for the exponent of $p$
in the prime factorization of $n$.

\begin{lemma}
\label{lem:capacity}
Let $p$ be a prime, and let $U(X)$ have nonnegative integer coefficients and $U(1)=m$.
\begin{enumerate}
\item For $a\ge1$, $0\le r<p^{a-1}$ and $0\le d<p$, let $c_{r,d}$ be the sum of the
coefficients of $U$ at exponents congruent to $r+dp^{a-1}$ modulo $p^a$. Then
\begin{equation}
 \Phi_{p^a}\mid U
 \quad\Longleftrightarrow\quad
 c_{r,0}=\cdots=c_{r,p-1}\quad\hbox{for every }r.
 \label{eq:balance}
\end{equation}
\item $U$ has at most $v_p(m)$ selected $p$-levels.
\item Let $U=\sum_{j=1}^mX^{x_j}$ for labelled points $x_1,\ldots,x_m$, not necessarily
distinct, and let $k\ge0$. If $U$ has $b$ selected $p$-levels greater than $k$, then each
set of labels with the same residue modulo $p^k$ has a multiple of $p^b$ elements.
Conversely, if each such set has a multiple of $p^b$ elements, the base-$p$ digits of the
points beyond the $k$th can be chosen so that $U$ has $b$ selected $p$-levels greater than $k$.
\end{enumerate}
\end{lemma}
\begin{proof}
Write $\zeta_n=e^{2\pi i/n}$ for $n\ge1$. At $\zeta_{p^a}$, $U$ takes the value
$\sum_{r,d}c_{r,d}\zeta_{p^a}^{r}\zeta_p^d$.
Eliminating $\zeta_p^{p-1}$ by $1+\cdots+\zeta_p^{p-1}=0$ gives
coefficients $c_{r,d}-c_{r,p-1}$, for $0\le d<p-1$, on the basis
\[
 \{\zeta_{p^a}^{r}\zeta_p^d:
     0\le r<p^{a-1},\ 0\le d<p-1\}
\]
of $\mathbb Q(\zeta_{p^a})$, which proves \eqref{eq:balance}. Distinct cyclotomic
polynomials are coprime, so if $t$ of the $\Phi_{p^a}$ divide $U$, so does their product;
evaluating at $1$ gives $p^t\mid m$, which proves (2).

For the forward implication in (3), the case $b=0$ is immediate. For $b\ge1$, let $a>k$ be the smallest selected $p$-level greater than $k$. By (1), each set of
labels with the same residue modulo $p^{a-1}$ splits into $p$ sets of equal size according
to the $a$th digit. By induction on $b$, each of these has a multiple of $p^{b-1}$ elements,
so the sets modulo $p^{a-1}$ have multiples of $p^b$ elements. The sets modulo $p^k$ are
unions of these. Conversely, if every block modulo $p^k$ has size divisible by $p^b$,
split each occupied block into $p$ equal parts at each of the next $b$ digits.
Set all subsequent digits to zero. The selected levels above $k$ are then exactly
$k+1,\ldots,k+b$.
\end{proof}

Now fix, for each $p\in\mathcal P$, a set of $\alpha_p$ positive integers
\[
 I_p=\{a_{p,1}<\cdots<a_{p,\alpha_p}\},\qquad a_{p,0}=0,
 \qquad g_{p,i}=a_{p,i}-a_{p,i-1}-1,
\]
and write $S=(I_p)_{p\in\mathcal P}$. Put
\begin{equation}
 X_{p,i}=p^{g_{p,i}},\qquad u_p=a_{p,\alpha_p},\qquad
 n(S)=\prod_p p^{u_p}=m\prod_{(p,i)\in J}X_{p,i}.
 \label{eq:period}
\end{equation}
The $i$th \emph{gap} in direction $p$ consists of the $g_{p,i}$ digit positions strictly
between $a_{p,i-1}$ and $a_{p,i}$, so there are $X_{p,i}$ possible words of digits in it.
For a nonempty $H\subseteq\mathcal P$ and indices $1\le i_p\le\alpha_p$ ($p\in H$) put
\begin{equation}
 t(H,\boldsymbol i)=\prod_{p\in H}p^{a_{p,i_p}}.
 \label{eq:orders}
\end{equation}
There are $\prod_p(1+\alpha_p)-1$ such numbers, and all of them divide $n(S)$.
A \emph{canonical set} for $S$ is a set $A\subseteq\Z/n(S)\Z$ with $|A|=m$ whose mask
$A(X)=\sum_{x\in A}X^x$ is divisible, modulo $X^{n(S)}-1$, by $\Phi_t$ for every $t$
in \eqref{eq:orders}. This is well defined because each such $\Phi_t$ divides $X^{n(S)}-1$.

On $\Z/n\Z$ we write $1_B$ for the indicator function of a set $B$, $U*V$ for cyclic
convolution, and $\widehat U(k)=\sum_xU(x)e^{2\pi\mathrm ikx/n}$. Then
$\widehat{U*V}=\widehat U\,\widehat V$, and the transform of the constant function $1$
vanishes at every $k\ne0$. The value $\widehat U(k)$ is the mask of $U$ evaluated at a
root of unity of order $n/\gcd(k,n)$.

The following set is the complement constructed in the proof of \cite[Theorem~A]{CM99}:
\begin{equation}
 B_S=\left\{
 \sum_{p\in\mathcal P}\frac{n(S)}{p^{u_p}}
    \sum_{\substack{1\le a\le u_p\\a\notin I_p}}e_{p,a}p^{a-1}
       \pmod{n(S)}:\ 0\le e_{p,a}<p
 \right\}.
 \label{eq:complement}
\end{equation}

\begin{proposition}
\label{prop:complement}
The set $B_S$ contains $0$ and has $n(S)/m$ elements. For a function
$U:\Z/n(S)\Z\to\{0,1,2,\ldots\}$ of total mass $m$, the following are equivalent:
\begin{enumerate}
 \item the mask of $U$ vanishes at the primitive roots of unity of every order in \eqref{eq:orders};
 \item $U*1_{B_S}=1$ on $\Z/n(S)\Z$.
\end{enumerate}
If they hold, $U$ is the indicator function of a canonical set, its selected $p$-levels are
exactly the elements of $I_p$ for $p\in\mathcal P$, and it has no selected levels at other
primes. In particular every canonical set $A$ satisfies $A\oplus B_S=\Z/n(S)\Z$.
\end{proposition}
\begin{proof}
Modulo $p^{u_p}$, the terms in \eqref{eq:complement} belonging to the other primes vanish.
The remaining contribution is $n(S)/p^{u_p}$ times a base-$p$ expansion whose digits at
the selected levels $a\in I_p$ are zero. The multiplier is a unit modulo $p^{u_p}$, so
different choices of the $e_{p,a}$ give different residues. The Chinese remainder theorem
therefore gives $|B_S|=\prod_p p^{u_p-\alpha_p}=n(S)/m$.

Let a character have order $t\mid n(S)$. Its value on $1_{B_S}$ is a product of geometric
sums of length $p$, one for each unselected level $a\le u_p$, $a\notin I_p$.
If $c=v_p(t)>0$, the ratio of the sum for $a$ has order $p^{\max(c-a+1,0)}$, and the sum
vanishes exactly when $c=a$. If $c=0$, the sum equals $p$. Hence $\widehat{1_{B_S}}$
vanishes at a nontrivial character exactly when its order is not one of the numbers in
\eqref{eq:orders}. At the trivial character, $\widehat U\,\widehat{1_{B_S}}=m\cdot n(S)/m=n(S)$.
At the characters whose order is in \eqref{eq:orders}, the product vanishes exactly when (1)
holds. By Fourier inversion, (1) and (2) are equivalent. Since $0\in B_S$ and all summands
are nonnegative, $U(x)\le(U*1_{B_S})(x)=1$. Finally, $U$ has at most $\alpha_p$ selected
$p$-levels by Lemma~\ref{lem:capacity}, so they are the elements of $I_p$, and it has none at
primes $\ell\notin\mathcal P$, where $v_\ell(m)=0$.
\end{proof}

\section{A box criterion}
\label{sec:boxes}

At each selected digit, assign an auxiliary coordinate to every occupied parent prefix.
A point specifies one value of one coordinate at each selected level and leaves the
other coordinates free. It therefore determines a cylinder box in a finite product space.
Two such boxes are disjoint precisely when their points share a parent and choose
different child digits at some selected level. The theorem below identifies this
geometric separation condition with the pure and mixed cyclotomic conditions.

Fix $S$ as in Section~\ref{sec:levels}, and let $x_1,\ldots,x_m$ be residues modulo $n(S)$,
not necessarily distinct. We call $b$ the \emph{label} of $x_b$ and put
$A(X)=\sum_{b=1}^mX^{x_b}$. Let $(p,i)\in J$ and $a=a_{p,i}$. The \emph{parent} of $b$ at
$(p,i)$ is the set $B_{p,i}(b)$ of labels $c$ with $x_c\equiv x_b\pmod{p^{a-1}}$, and the
\emph{child digit} $c_{p,i}(b)$ is the $a$th base-$p$ digit of $x_b$. To each parent $B$ at
$(p,i)$ attach a variable $\xi_{p,i,B}\in\{0,\ldots,p-1\}$. Let $\Omega$ be the finite set of
all assignments of values to these variables, with the uniform probability measure, and let
\begin{equation}
 E_b=\{\xi\in\Omega:\xi_{p,i,B_{p,i}(b)}=c_{p,i}(b)
                      \text{ for every }(p,i)\in J\}.
 \label{eq:box}
\end{equation}
Each \emph{box} $E_b$ has measure $\prod_p p^{-\alpha_p}=1/m$.

\begin{lemma}
\label{lem:contrasts}
Let $V_p=\mathbb Q^p/\mathbb Q(1,\ldots,1)$, and let $v_0,\ldots,v_{p-1}$ be the images of the
coordinate vectors. For $e=(p,i)\in J$ let
\[
 V_e=\bigoplus_{B}V_p,
 \qquad u_e(b)=v_{c_{p,i}(b)}\text{ in the summand of }B_{p,i}(b),
\]
where $B$ runs over the parents at $e$. For every $t(H,\boldsymbol i)$ in \eqref{eq:orders},
\begin{equation}
 \Phi_{t(H,\boldsymbol i)}\mid A
 \quad\Longleftrightarrow\quad
 T_{H,\boldsymbol i}:=
       \sum_{b=1}^m\bigotimes_{p\in H}u_{(p,i_p)}(b)=0.
 \label{eq:tensor}
\end{equation}
\end{lemma}
\begin{proof}
Let $e=(p,i)$ and $a=a_{p,i}$, fix a primitive $p^a$th root of unity $\zeta_{p^a}$, and put
$\zeta_p=\zeta_{p^a}^{p^{a-1}}$. If the labels in $B$ have residue $r$ modulo $p^{a-1}$, send
$v_d$ in the summand of $B$ to $\zeta_{p^a}^r\zeta_p^d$. This respects the relation
$\sum_dv_d=0$, and by the basis in the proof of Lemma~\ref{lem:capacity} the resulting map
$V_e\to\Q(\zeta_{p^a})$ is injective.

For pairwise coprime prime powers $q_p$, multiplication is an isomorphism
\[
 \bigotimes_{p\in H}\mathbb Q(\zeta_{q_p})
       \longrightarrow\mathbb Q(\zeta_{\prod_{p\in H}q_p}),
\]
since the product of the roots has order $\prod q_p$, so the map is onto, and both sides
have dimension $\prod\varphi(q_p)$. Tensor products of injective linear maps are injective,
so the tensor product of the maps above for $(p,i_p)$, $p\in H$, is injective. It sends
$T_{H,\boldsymbol i}$ to $A(\prod_{p\in H}\zeta_{p^{a_{p,i_p}}})$, the value of $A$ at a
primitive root of unity of order $t(H,\boldsymbol i)$. Since $A$ has rational coefficients,
this value is $0$ if and only if $\Phi_{t(H,\boldsymbol i)}\mid A$.
\end{proof}

\begin{theorem}
\label{thm:box}
For residues $x_1,\ldots,x_m$ as above, the following are equivalent:
\begin{enumerate}
 \item $\Phi_t\mid A$ for every $t$ in \eqref{eq:orders};
 \item $\sum_{b=1}^m1_{E_b}=1$ on $\Omega$;
 \item the $m$ boxes are pairwise disjoint.
\end{enumerate}
The boxes $E_b$ and $E_c$ are disjoint if and only if, for some $(p,i)\in J$, the labels
$b$ and $c$ have the same parent and different child digits at $(p,i)$.
\end{theorem}
For distinct residues the common complement gives a geometric
interpretation of the last condition. Two translates of that
complement must not overlap. In digit coordinates this forces a
pair to separate at a selected level, as we explain below. To
count labelled configurations we prove the result directly, even
when some residues repeat. Decompose the sum of box indicators by
the coordinates on which it depends. The cyclotomic conditions
control the terms with at most one coordinate per prime. Nesting
then determines the other terms from these.

\begin{proof}
For a variable with values in $\{0,\ldots,p-1\}$ put $\psi_{p,d}(\xi)=1_{\{\xi=d\}}-1/p$.
These functions span the functions of mean zero, with the single relation
$\sum_d\psi_{p,d}=0$, so $v_d\mapsto\psi_{p,d}$ identifies $V_p$ with this space.
The space of functions on $\Omega$ is the orthogonal direct sum, over all sets $U$ of
variables, of the functions that have mean zero in each variable of $U$ and do not depend on
the other variables.

Let $K(b)$ be the set of variables that occur in the definition of $E_b$. For a nonempty set
$U$ of variables, the component of $F=\sum_b1_{E_b}$ in the summand of $U$ is
\begin{equation}
 C_U=
 \left(\prod_p p^{|U_p|-\alpha_p}\right)
 \sum_{b:U\subseteq K(b)}\prod_{v\in U}
              \psi_{p(v),d_v(b)}(\xi_v),
 \label{eq:component}
\end{equation}
where $U_p$ is the set of variables of $U$ in direction $p$, and $p(v)$ and $d_v(b)$ are the
prime and the child digit of $b$ belonging to $v$. The constant component of $F$ is
$m\prod_pp^{-\alpha_p}=1$. If $U$ contains at most one variable in each direction, say
$\xi_{p,i_p,B_p}$ for $p\in H$, then $C_U$ is, up to the nonzero scalar in
\eqref{eq:component}, the component of $T_{H,\boldsymbol i}$ in the summand
$\bigotimes_{p\in H}V_p$ of the parents $B_p$. By Lemma~\ref{lem:contrasts}, these $C_U$ all
vanish if and only if (1) holds.

Now let $U$ contain several variables in some direction. If no label has all the parents
prescribed by $U$, then $C_U=0$. Otherwise let $U^*$ consist of the variable at the largest
level in each direction occurring in $U$. A label with the parent prescribed at the largest
level has the parents prescribed at the smaller levels and fixed child digits $d_v^*$ there,
so the labels contributing to $C_U$ and to $C_{U^*}$ are the same, and \eqref{eq:component}
gives
\begin{equation}
 C_U=
 \left(\prod_p p^{|U_p|-|U_p^*|}\right)
 \left(\prod_{v\in U\setminus U^*}
               \psi_{p(v),d_v^*}(\xi_v)\right) C_{U^*}.
 \label{eq:deepest}
\end{equation}
As $U^*$ has at most one variable in each direction, (1) implies $C_{U^*}=0$ and hence
$C_U=0$. So (1) implies that $F$ is constant, which is (2). Conversely, (2) implies that all
nonconstant components vanish, and in particular (1).

Clearly (2) implies (3). Conversely, if the $m$ boxes of measure $1/m$ are disjoint, their
union has measure $1$, so it is all of $\Omega$, and (2) holds. Finally, two boxes intersect
unless they prescribe different values for a common variable, which is the condition in
the last sentence of the theorem.
\end{proof}

For distinct residues, the two-point test in Theorem~\ref{thm:box} also follows from
Sands' divisor-exclusion theorem~\cite{Sands79} in the form of \cite[Theorem~2.5]{LabaLondner2022}.
Apply it to $\{x_1,\ldots,x_m\}$ and the standard complement $B_S$.
By \eqref{eq:complement}, the $p$-coordinate of a difference in $B_S-B_S$ is either
zero or has its first nonzero digit at an unselected level. All these choices occur
independently across the prime coordinates. Thus $x_b$ and $x_c$ first differ at a
selected level in some coordinate exactly when
$\gcd(x_b-x_c,n(S))\notin\{\gcd(z,n(S)):z\in B_S-B_S\}$.
This argument tests whether a proposed residue set tiles with
$B_S$. The box formulation additionally distinguishes which parents
separate each pair and works for labelled inputs with repetitions.
The partitions of the next section record exactly this information.
\section{Classification by partitions of the label set}
\label{sec:classification}

For fixed selected levels, compatibility depends on which points have equal gap words.
We first count these equality patterns, then assign actual words to their blocks.
This separates the finite classification from the gap alphabet sizes $X_{p,i}$.

Let $A$ be a canonical set for $S$. Two points of $A$ with the same digits at all selected
levels would have boxes without a conflicting variable, so by Theorem~\ref{thm:box} they
would intersect. Hence reading these digits is an injection from $A$ into
\begin{equation}
 \mathcal L=\prod_{p\in\mathcal P}\{0,\ldots,p-1\}^{\alpha_p},
 \qquad |\mathcal L|=m,
 \label{eq:labels}
\end{equation}
and therefore a bijection. We use it to label the points of $A$ by $\mathcal L$, and write
$\lambda=(\lambda_p)_{p\in\mathcal P}$ with $\lambda_p=(\lambda_{p,1},\ldots,\lambda_{p,\alpha_p})$.

For $(p,i)\in J$, the digits of a point in the $i$th gap in direction $p$ form a word, which
we identify with an integer in $\{0,\ldots,X_{p,i}-1\}$. This gives a \emph{gap function}
$f_{p,i}:\mathcal L\to\{0,\ldots,X_{p,i}-1\}$, and we let $\Pi_{p,i}$ be the partition of
$\mathcal L$ according to the value of $f_{p,i}$. Conversely, any functions $f_{p,i}$ with
these ranges determine a residue for each label: in direction $p$ it is
\begin{equation}
 x_p(\lambda)=\sum_{i=1}^{\alpha_p}
 \left(p^{a_{p,i-1}}f_{p,i}(\lambda)
       +p^{a_{p,i}-1}\lambda_{p,i}\right)
       \pmod {p^{u_p}},
 \label{eq:reconstruction}
\end{equation}
and the Chinese remainder theorem gives a residue modulo $n(S)$. The terms of
\eqref{eq:reconstruction} occupy disjoint ranges of digit positions, and different labels
differ in some selected digit, so different labels receive different residues.

For a partition $\Pi$, write $\lambda\equiv_\Pi\mu$ when $\lambda$ and $\mu$ lie in
the same block. For labels with $\lambda_p\ne\mu_p$ let
$\ell_p(\lambda,\mu)=\min\{i:\lambda_{p,i}\ne\mu_{p,i}\}$, and set
\begin{equation}
 E_p(\lambda,\mu)=
 \begin{cases}
 0,&\lambda_p=\mu_p,\\
 \displaystyle\prod_{j=1}^{\ell_p(\lambda,\mu)}
      1_{\{\lambda\equiv_{\Pi_{p,j}}\mu\}},&\lambda_p\ne\mu_p.
 \end{cases}
 \label{eq:separation}
\end{equation}
Suppose $\lambda_p\ne\mu_p$ and write $\ell=\ell_p(\lambda,\mu)$. At $(p,i)$ with $i<\ell$ the
two labels have the same child digit, and at $(p,i)$ with $i>\ell$ they have different parents.
At $(p,\ell)$ their child digits differ, and their parents agree exactly when their gap words
agree in the gaps $1,\ldots,\ell$, that is, when $E_p(\lambda,\mu)=1$. By
Theorem~\ref{thm:box}, the boxes of $\lambda$ and $\mu$ are therefore disjoint if and only if
$E_p(\lambda,\mu)=1$ for some $p$. We call a family $\boldsymbol\Pi=(\Pi_{p,i})_{(p,i)\in J}$
of partitions of $\mathcal L$ \emph{compatible} if
\begin{equation}
 \mathcal I(\boldsymbol\Pi)=
 \prod_{\lambda<\mu}
    \left(1-\prod_{p\in\mathcal P}(1-E_p(\lambda,\mu))\right)=1,
 \label{eq:compatibility}
\end{equation}
where $<$ is a fixed total order on $\mathcal L$. So the residues defined by gap functions
have pairwise disjoint boxes if and only if their partitions are compatible.

\begin{theorem}
\label{thm:classification}
Let $R(S)$ be the number of canonical sets for $S$. These sets correspond bijectively to
the pairs consisting of
\begin{enumerate}
 \item a compatible family $\boldsymbol\Pi$ of partitions of $\mathcal L$, and
 \item for each $(p,i)\in J$, an injective map from the blocks of $\Pi_{p,i}$ to
       $\{0,\ldots,X_{p,i}-1\}$.
\end{enumerate}
Consequently, with $\fall{X}{k}=X(X-1)\cdots(X-k+1)$, the polynomial
\begin{equation}
 C_m(\boldsymbol X)=
 \sum_{\boldsymbol\Pi:\,\mathcal I(\boldsymbol\Pi)=1}
           \prod_{(p,i)\in J}\fall{X_{p,i}}{|\Pi_{p,i}|}
 \quad\hbox{satisfies}\quad R(S)=C_m((p^{g_{p,i}})).
 \label{eq:count-polynomial}
\end{equation}
\end{theorem}
\begin{proof}
The injective maps in (2) define gap functions, and \eqref{eq:reconstruction} turns them into
$m$ distinct residues. Their boxes are disjoint because $\boldsymbol\Pi$ is compatible, so by
Theorem~\ref{thm:box} they form a canonical set; by Proposition~\ref{prop:complement} its
selected levels are exactly those in $S$. Conversely, a canonical set determines its labels,
its gap functions, their partitions, and the injective maps induced on the blocks. Reading
digits inverts \eqref{eq:reconstruction}, so the two constructions are inverse to each other.

A partition with $k$ blocks admits $\fall{X}{k}$ injective maps from its blocks to a set with $X$
elements. Compatibility depends only on the partitions, so these numbers multiply over the
gaps, which gives \eqref{eq:count-polynomial}.
\end{proof}

\begin{proposition}
\label{prop:degree}
For $(p,i)\in J$, put $d_{p,i}=m/p^{\alpha_p-i+1}$ and define
\[
 \rho_{p,i}(\lambda)=
 \bigl((\lambda_q)_{q\in\mathcal P\setminus\{p\}},
       (\lambda_{p,1},\ldots,\lambda_{p,i-1})\bigr),
\]
where the second component is empty when $i=1$.
In a compatible family, every block of $\Pi_{p,i}$ is a union of fibers of $\rho_{p,i}$.
There are $d_{p,i}$ such fibers, each of size $p^{\alpha_p-i+1}$, so
\begin{equation}
 1\le|\Pi_{p,i}|\le d_{p,i}<m.
 \label{eq:block-bound}
\end{equation}
Consequently
\begin{equation}
 C_m(\boldsymbol X)=\sum_{\boldsymbol u}A_{\boldsymbol u}
                   \prod_{p,i}X_{p,i}^{u_{p,i}},\qquad
 A_{\boldsymbol u}\in\mathbb Z,\qquad
 1\le u_{p,i}\le d_{p,i}
 \label{eq:ordinary}
\end{equation}
for every nonzero coefficient, and $C_m(\boldsymbol1)=1$.
\end{proposition}
\begin{proof}
Let $\lambda\ne\mu$ satisfy $\rho_{p,i}(\lambda)=\rho_{p,i}(\mu)$. They differ only in
direction $p$, and $\ell_p(\lambda,\mu)\ge i$. Thus $E_q(\lambda,\mu)=0$ for every $q\ne p$,
compatibility requires $E_p(\lambda,\mu)=1$, and by \eqref{eq:separation} the two labels lie in
the same block of $\Pi_{p,i}$. So each fiber lies in one block. A fiber is obtained by fixing
$\rho_{p,i}$ and letting the remaining $\alpha_p-i+1$ selected $p$-digits vary, which gives
the size and the number of the fibers and hence \eqref{eq:block-bound}.

Each falling factorial in \eqref{eq:count-polynomial} has integer coefficients, zero constant
term, and degree equal to the number of blocks, which gives \eqref{eq:ordinary}. Since
$\fall{1}{k}=0$ for $k\ge2$, only the family in which every partition has one block contributes to
$C_m(\boldsymbol1)$. This family is compatible, because then $E_p(\lambda,\mu)=1$ whenever
$\lambda_p\ne\mu_p$, so $C_m(\boldsymbol1)=1$.
\end{proof}

If $m$ has exactly two distinct prime factors $p,q$ and $1\notin I_p\cup I_q$, all points
of a canonical set have the same lowest digit in base $p$ or in base $q$
\cite[Lemma~3.3]{CM99}. This is the common-digit step in the recurrence of
\cite[Section~3.2, Proposition~3.1]{CompanionI}. Dutkay and Kraus \cite[Example~4.6]{DK2018} give a Szab\'o construction
modulo $900$ in which the lowest digit varies in all three prime directions.
The standard complement in their construction is the $B_S$ below, given as $A$ in
Lagarias and Szab\'o~\cite[proof of Theorem~2.1, (2.4)]{LS2001}.

\begin{example}
\label{ex:three-primes}
Let $m=30$ and $I_2=I_3=I_5=\{2\}$. Then $n(S)=900$, the first gaps have
$X_{2,1}=2$, $X_{3,1}=3$, $X_{5,1}=5$, and \eqref{eq:complement} is
\[
 B_S=\{225a+100b+36c\pmod {900}:
          0\le a<2,\ 0\le b<3,\ 0\le c<5\}.
\]
Let
\[
\begin{split}
A=\{&0,6,30,60,90,165,180,186,210,220,\allowbreak
240,270,300,360,366,\\
&450,480,520,540,546,570,600,615,630,660,726,750,780,810,820\}.
\end{split}
\]
Expanding the $30\cdot2\cdot3\cdot5=900$ products on the left of
\begin{equation}
 \left(\sum_{a\in A}X^a\right)
 (1+X^{225})(1+X^{100}+X^{200})
 (1+X^{36}+X^{72}+X^{108}+X^{144})
 \equiv \sum_{j=0}^{899}X^j\pmod {X^{900}-1}
 \label{eq:three-primes-product}
\end{equation}
and reducing the exponents modulo $900$, each of $0,\ldots,899$ occurs once.
So $A\oplus B_S=\Z/900\Z$, and by Proposition~\ref{prop:complement} the set $A$ is canonical
for $S$. But $A$ reduces to $\{0,1\}$ modulo $2$, modulo $3$ and modulo $5$, so in no
direction do all its points have the same lowest digit.
\end{example}

\subsection{A recursion for the coefficients}
\label{sec:recursion}

We compute \eqref{eq:count-polynomial} by building the partitions of a compatible family
one at a time.

Order $\mathcal L=(\lambda_1,\ldots,\lambda_m)$ and the gap indices
$J=(j_1,\ldots,j_h)$, where $h=\sum_p\alpha_p$.
A partition of $\mathcal L$ is encoded by a restricted-growth word
$c=(c_1,\ldots,c_m)$ satisfying
\begin{equation}
 c_1=1,\qquad 1\le c_t\le1+\max_{s<t}c_s\quad(2\le t\le m).
 \label{eq:rgs}
\end{equation}
Two labels lie in the same block if and only if they have the same letter, and numbering the
blocks in order of first occurrence makes this encoding a bijection.
By Proposition~\ref{prop:degree}, the partition for gap $j_a=(p,i)$ has at most
$d_a=d_{p,i}$ blocks, so a prefix with $k$ blocks only needs the extensions
\begin{equation}
 b=1,\ldots,\min(k+1,d_a).
 \label{eq:next-letter}
\end{equation}
The empty prefix has only the extension $b=1$.

For a tuple $\mathbf{c}_{<a}=(c^{(1)},\ldots,c^{(a-1)})$ of completed words, let
$D(\mathbf{c}_{<a})$ be the sum of
$\prod_{r=a}^{h}\fall{X_{j_r}}{|\Pi_{j_r}|}$ over its compatible completions.
Thus only the unassigned gaps contribute to this weight. For each function,
the first applicable case in the following recursion is used:
\begin{equation}
\begin{aligned}
 D(\mathbf{c}_{<a})&=0&&\text{if a pair has no surviving separating direction},\\
 D(\mathbf{c}_{<a})&=\mathcal I(\mathbf{c}_{<a})&&\text{if }a=h+1,\\
 D(\mathbf{c}_{<a})&=W_a(\mathbf{c}_{<a},())&&\text{otherwise},\\
 W_a(\mathbf{c}_{<a},c)&=0&&\text{if a pair has no surviving separating direction},\\
 W_a(\mathbf{c}_{<a},c)&=
    \sum_{b=1}^{\min(k+1,d_a)}W_a(\mathbf{c}_{<a},(c,b))
       &&\text{if }0<|c|<m,\\
 W_a(\mathbf{c}_{<a},())&=W_a(\mathbf{c}_{<a},(1)),\\
 W_a(\mathbf{c}_{<a},c)&=\fall{X_{j_a}}{k}D(\mathbf{c}_{<a},c)
       &&\text{if }|c|=m,
\end{aligned}
 \label{eq:recursion}
\end{equation}
where $k=\max c$ for a nonempty prefix, and $D(\mathbf{c}_{<a},c)$ means that
$c$ has been appended to the tuple of completed words.
For $\lambda\ne\mu$, the separating directions are at first
those $p$ with $\lambda_p\ne\mu_p$. A direction $p$ is removed as soon as some partition
$\Pi_{p,j}$ with $j\le\ell_p(\lambda,\mu)$ puts the two labels in different blocks, because
then $E_p(\lambda,\mu)=0$ whatever the later partitions are. The rule is applied whenever
both labels have letters, also inside an unfinished word. If no direction remains for some
pair, every completion has $\mathcal I=0$.

\begin{proposition}
\label{prop:recursion}
The recursion \eqref{eq:recursion} terminates and returns
$D(())=C_m(\boldsymbol X)$. Expanding the falling factorials gives the coefficients
$A_{\boldsymbol u}$ in \eqref{eq:ordinary}. Grouping instead by the vector of block counts
gives nonnegative integers $B_{\boldsymbol k}$ such that
\begin{equation}
 C_m(\boldsymbol X)=\sum_{\boldsymbol k}B_{\boldsymbol k}
                         \prod_{p,i}\fall{X_{p,i}}{k_{p,i}}.
 \label{eq:falling-basis}
\end{equation}
\end{proposition}
\begin{proof}
Each step appends one of the $hm$ letters or completes a word, so the recursion tree is
finite. Restricted-growth words enumerate each partition once, and by
Proposition~\ref{prop:degree} the bound in \eqref{eq:next-letter} loses no compatible family.
The pruning rule only removes families with $\mathcal I=0$. At a leaf,
\eqref{eq:compatibility} accepts exactly the compatible families, each with weight
$\prod_j\fall{X_j}{|\Pi_j|}$, and their sum is \eqref{eq:count-polynomial}.
Grouping by block counts gives \eqref{eq:falling-basis}.
\end{proof}

Thus $B_{\boldsymbol k}$ counts the compatible partition families with
$|\Pi_{p,i}|=k_{p,i}$ for every gap. Keeping these coefficients gives the nonnegative
evaluation \eqref{eq:positive-rational}; expanding the falling factorials gives
\eqref{eq:rational}. During the recursion, the full partitions determine compatibility:
equal block counts can have different incidences across gaps.

\section{A formula with nonnegative terms}
\label{sec:haar}

In the Haar model, each new digit refines the partition of labels having equal prefixes.
An unchanged partition may persist for arbitrarily many digits. Summing these repetitions
geometrically leaves only strict refinements, of which there are at most $m-1$ in a history.
We use temporary labels $[m]=\{1,\ldots,m\}$ in every prime direction. The rational weights
of the separate histories multiply, while their shared labels retain the mixed
compatibility through the indicator $\mathcal J$ defined below.

Fix $p\in\mathcal P$. After the first $k$ base-$p$ digits have been read, the labels are
partitioned according to the residues of the points modulo $p^k$. By \eqref{eq:balance},
$k+1$ is a selected $p$-level exactly when every block of this partition splits into $p$
blocks of equal size at the next digit. A \emph{state} consists of a partition $P$ of $[m]$,
the number $s$ of selected $p$-levels found so far, and the list $\eta$ of the pairs $(P',Q')$
of consecutive partitions at these levels. We start with $P=\{[m]\}$, $s=0$ and $\eta=()$.
A state with $s=\alpha_p$ is \emph{terminal}. A state with $s<\alpha_p$ is \emph{discarded}
if some block of $P$ has a size not divisible by $p^{\alpha_p-s}$; by
Lemma~\ref{lem:capacity}(3), the points can then not have $\alpha_p$ selected $p$-levels.

Let $Q$ be a partition refining $P$, and let $r_B(Q)$ be the number of blocks of $Q$ contained
in $B\in P$. The next digit produces $Q$ with probability
\begin{equation}
 t_p(P,Q)=p^{-m}\prod_{B\in P}\fall{p}{r_B(Q)},
 \qquad 1\le r_B(Q)\le p,
 \label{eq:digit-transition}
\end{equation}
because the blocks of $Q$ inside $B$, ordered by their smallest labels, must receive distinct
digits, in $\fall{p}{r_B(Q)}$ ways, out of $p^m$ equally likely assignments of digits to the
labels. In particular the partition does not change with probability
\begin{equation}
 w_p(P)=t_p(P,P)=p^{|P|-m}.
 \label{eq:wait}
\end{equation}
In a state that is neither terminal nor discarded, every block has at least $p$ elements,
so $|P|\le m/p$ and $w_p(P)<1$. The probability that the partition stays equal to $P$ for
some number of digits and then becomes a given $Q\ne P$ is therefore
\begin{equation}
 e_p(P,Q)=\sum_{a\ge0}w_p(P)^at_p(P,Q)
          =\frac{t_p(P,Q)}{1-w_p(P)}.
 \label{eq:strict-edge}
\end{equation}
After such a step, $s$ increases by one and $(P,Q)$ is appended to $\eta$ if every block of
$P$ splits into $p$ blocks of $Q$ of equal size; otherwise $s$ and $\eta$ do not change.

A \emph{history} in direction $p$ is a sequence of such steps, each to a strict refinement,
that starts at the initial state, passes only through states that are neither terminal nor
discarded, and ends at a terminal state. Each step increases the number of blocks, so a
history has at most $m-1$ steps, and the set $\mathcal H_p$ of histories is finite. For
$\tau\in\mathcal H_p$ put
\begin{equation}
 W_p(\tau)=\prod_{(P,Q)\text{ a step of }\tau}e_p(P,Q).
 \label{eq:history-weight}
\end{equation}
For $\boldsymbol\tau=(\tau_p)_{p\in\mathcal P}\in\prod_p\mathcal H_p$, let
$\mathcal J(\boldsymbol\tau)=1$ if for any two labels $b\ne c$ there are $p\in\mathcal P$ and
a pair $(P,Q)$ in the list $\eta$ of $\tau_p$ such that $b$ and $c$ lie in the same block of $P$
and in different blocks of $Q$; otherwise $\mathcal J(\boldsymbol\tau)=0$.

\begin{theorem}
\label{thm:haar}
We have
\begin{equation}
 \displaystyle
 d_m=\sum_{\boldsymbol\tau\in\prod_p\mathcal H_p}
        \mathcal J(\boldsymbol\tau)\prod_pW_p(\tau_p).
 \label{eq:haar-formula}
\end{equation}
\end{theorem}
\begin{proof}
Fix $p$. The base-$p$ digits of the points determine the sequence of partitions, and deleting
the repetitions from it gives a sequence of strict refinements. Each $\tau\in\mathcal H_p$
corresponds to the event that this sequence begins with $\tau$, and these events are
disjoint. Since the digits are independent, the probability of this event is the product,
over the steps of $\tau$, of the probabilities \eqref{eq:strict-edge}, each of which already
includes the repetitions before the step. So the event has probability $W_p(\tau)$.

Suppose the points satisfy the CM condition at some finite depth. Then each direction $p$ has
exactly $\alpha_p$ selected levels, and by Lemma~\ref{lem:capacity}(3) no state before the last
of them is discarded, so the digits in direction $p$ follow some $\tau_p\in\mathcal H_p$.
Conversely, suppose the digits follow $\boldsymbol\tau$. At each recorded selected
transition $(P,Q)$, the parents of Section~\ref{sec:boxes} are the blocks of $P$.
Within a block of $P$, two labels have different child digits exactly when they lie in
different blocks of $Q$. By Theorem~\ref{thm:box}, the points satisfy the CM condition if and only if
$\mathcal J(\boldsymbol\tau)=1$. The digits in different directions are independent, so
summing over $\boldsymbol\tau$ gives \eqref{eq:haar-formula}.
\end{proof}

\section{Finite cyclic groups and the formula for \texorpdfstring{$d_m$}{d\_m}}
\label{sec:probability}

For a subset $A$ of $\Z/M\Z$, the divisibility of $A(X)$ by $\Phi_t$ with $t\mid M$ is defined
modulo $X^M-1$, so selected levels and the CM condition make sense for $A$.

\begin{proposition}
\label{prop:lifting}
Let $T_{\mathrm{CM}}(M,m)$ be the number of $m$-element subsets of $\Z/M\Z$ that satisfy the
CM condition with selected levels $S$ such that $n(S)\mid M$. Reduction modulo $n(S)$ maps
these sets with levels $S$ onto the canonical sets for $S$. Each
canonical set has exactly $(M/n(S))^m$ preimages, all of which tile
$\Z/M\Z$. Consequently
\begin{equation}
 T_{\mathrm{CM}}(M,m)=\sum_{S:n(S)\mid M}
              \left(\frac{M}{n(S)}\right)^mR(S).
 \label{eq:finite-count}
\end{equation}
If $T(M,m)$ is the number of $m$-element subsets of $\Z/M\Z$ that tile $\Z/M\Z$, then
$T(M,m)=T_{\mathrm{CM}}(M,m)$ by Theorem~\ref{thm:characterization}.
\end{proposition}
\begin{proof}
For clarity we give the lifting count for all the prime directions at once.
If $n(S)\mid M$, reduction preserves the mask at each root of order
in \eqref{eq:orders}. Proposition~\ref{prop:complement} makes the
reduction injective on $A$ and identifies its image as a canonical set.
Each residue of that set has $M/n(S)$ independent lifts. Every lift
tiles with complement
$\{b+n(S)j:b\in B_S,\ 0\le j<M/n(S)\}$, and the selected levels
determine $S$ uniquely.

Conversely, for $A\oplus B=\Z/M\Z$ the two factors partition the
prime-power orders dividing $M$ by \cite[Lemma~2.1(2)]{CM99}.
Thus $n(S)\mid M$. Integer representatives of $A$ tile $\Z$ with
complement $B+M\Z$, so Theorem~\ref{thm:characterization} supplies
the mixed conditions for every subset of $\mathcal P$.

\end{proof}

Substituting \eqref{eq:ordinary} into \eqref{eq:finite-count} extends
\cite[Proposition~3.3]{CompanionI} to all cardinalities. Write
$M=c\prod_{p\in\mathcal P}p^{b_p}$ with $\gcd(c,m)=1$, and let
\[
 h_b(z_0,\ldots,z_a)=\sum_{\substack{t_0+\cdots+t_a=b\\t_0,\ldots,t_a\ge0}}\prod_{i=0}^az_i^{t_i},
 \qquad h_b=0\quad(b<0),
\]
be the complete homogeneous symmetric polynomials. Then
\begin{equation}
 T_{\mathrm{CM}}(M,m)=c^m\sum_{\boldsymbol u}A_{\boldsymbol u}
    \prod_{p\in\mathcal P}
       h_{b_p-\alpha_p}(p^m,p^{u_{p,1}},\ldots,p^{u_{p,\alpha_p}}).
 \label{eq:homogeneous}
\end{equation}
Indeed, $v_p(M/n(S))=b_p-u_p$, and $t_0=b_p-u_p$ and the gaps $g_{p,1},\ldots,g_{p,\alpha_p}$
are arbitrary nonnegative integers with $t_0+\sum_ig_{p,i}=b_p-\alpha_p$; the factor of the
corresponding term is $p^{mt_0+\sum_i u_{p,i}g_{p,i}}$. For $M\ge m$, division by
$\binom Mm$ gives the probability that a uniform $m$-element subset of $\Z/M\Z$ tiles that group.

In the digit model, the event that the points satisfy the CM condition with levels $S$
depends only on their residues modulo $n(S)$. By Proposition~\ref{prop:complement}, it occurs
exactly when these residues are distinct and form a canonical set, so its probability is
$m!R(S)/n(S)^m$. If the events for $S\ne S'$ both occurred, the residues
modulo $\lcm(n(S),n(S'))$ would have more than $\alpha_p$ selected $p$-levels for some $p$,
contrary to Lemma~\ref{lem:capacity}(2); so these events are disjoint.
Since $n(S)=m\prod_{p,i}p^{g_{p,i}}$, summing over $S$ gives
\begin{equation}
 d_m=\frac{m!}{m^m}\sum_{\boldsymbol g\ge0}
          C_m((p^{g_{p,i}}))\prod_{p,i}p^{-mg_{p,i}},
 \label{eq:spectral-series}
\end{equation}
a series of nonnegative terms.

\begin{theorem}
\label{thm:rational}
With the coefficients $A_{\boldsymbol u}$ of \eqref{eq:ordinary},
\begin{equation}
 \displaystyle
 d_m=B_m\sum_{\boldsymbol u}A_{\boldsymbol u}
                \prod_{(p,i)\in J}\frac1{1-p^{u_{p,i}-m}}\in\mathbb Q.
 \label{eq:rational}
\end{equation}
Let $s(k,u)$ be the signed Stirling numbers of the first kind, so that
$\fall{X}{k}=\sum_{u=1}^ks(k,u)X^u$, and for $1\le k<m$ put
\begin{equation}
 \Gamma_{p,k}(m)=\sum_{u=1}^k\frac{s(k,u)}{1-p^{u-m}}
               =\sum_{g\ge0}\fall{p^g}{k} p^{-mg}.
 \label{eq:gamma}
\end{equation}
Then $\Gamma_{p,k}(m)>0$, and with the coefficients $B_{\boldsymbol k}$ of \eqref{eq:falling-basis},
\begin{equation}
 \displaystyle
 d_m=B_m\sum_{\boldsymbol k}B_{\boldsymbol k}
                     \prod_{p,i}\Gamma_{p,k_{p,i}}(m).
 \label{eq:positive-rational}
\end{equation}
\end{theorem}
\begin{proof}
By \eqref{eq:ordinary}, every exponent $u_{p,i}$ is smaller than $m$. For each monomial, the
sum over all gap lengths of $|A_{\boldsymbol u}|\prod_{p,i}p^{(u_{p,i}-m)g_{p,i}}$ is therefore
a product of convergent geometric series. There are finitely many monomials, so the sum over
them may be exchanged with the sum over $\boldsymbol g$ in \eqref{eq:spectral-series}, which
gives \eqref{eq:rational}. The same argument applied to \eqref{eq:falling-basis} gives
\eqref{eq:gamma} and \eqref{eq:positive-rational}. The terms of the series in \eqref{eq:gamma}
are at most $p^{(k-m)g}$, they are nonnegative, and they are positive once $p^g\ge k$, so
$\Gamma_{p,k}(m)>0$.
\end{proof}

\section{A formula as a sum over graphs}
\label{sec:graphs}

For each pair of labels, compatibility requires separation in at least one prime direction.
Inclusion--exclusion expands this requirement over the possible directions. A term imposes
equalities of gap words along graph edges, so a gap with $\kappa$ components has $X^\kappa$
assignments: each component chooses a word, and distinct components may choose the same word.
The signs correct the overlaps between choices of separating directions. The resulting
terms give an explicit monomial expansion of the same polynomial $C_m$.

Let $\mathcal E=\binom{\mathcal L}{2}$ be the set of unordered pairs of labels. For
$e=\{\lambda,\mu\}\in\mathcal E$ put
\[
 D_e=\{p\in\mathcal P:\lambda_p\ne\mu_p\},\qquad
 \ell_p(e)=\ell_p(\lambda,\mu)\quad(p\in D_e).
\]
The set $D_e$ is nonempty. Let
\begin{equation}
 \mathfrak H_m=\prod_{e\in\mathcal E}
          \bigl(2^{D_e}\setminus\{\varnothing\}\bigr),
 \label{eq:graph-index}
\end{equation}
so that an element $H\in\mathfrak H_m$ chooses a nonempty subset $H_e\subseteq D_e$ for every
pair $e$. For $(p,i)\in J$ let $G_{p,i}(H)$ be the graph with vertex set $\mathcal L$ and
edge set
\begin{equation}
 \{e\in\mathcal E:p\in H_e,\ i\le\ell_p(e)\},
 \label{eq:graph-edges}
\end{equation}
let $\kappa_{p,i}(H)$ be its number of connected components, isolated vertices included, and put
\[
 \varepsilon(H)=(-1)^{\sum_{e\in\mathcal E}(|H_e|-1)}.
\]

\begin{theorem}
\label{thm:graphs}
We have
\begin{equation}
 C_m(\boldsymbol X)=
   \sum_{H\in\mathfrak H_m}\varepsilon(H)
       \prod_{(p,i)\in J}X_{p,i}^{\kappa_{p,i}(H)},
 \label{eq:graph-polynomial}
\end{equation}
and for every $H\in\mathfrak H_m$ and $(p,i)\in J$
\begin{equation}
 1\le\kappa_{p,i}(H)\le d_{p,i}<m.
 \label{eq:graph-bound}
\end{equation}
Consequently
\begin{equation}
 \displaystyle
 d_m=\frac{m!}{m^m}\sum_{H\in\mathfrak H_m}\varepsilon(H)
       \prod_{(p,i)\in J}
           \frac{1}{1-p^{\kappa_{p,i}(H)-m}}.
 \label{eq:graph-probability}
\end{equation}
\end{theorem}
\begin{proof}
Let $X_{p,i}$ be positive integers, and for each gap let
$f_{p,i}:\mathcal L\to\{0,\ldots,X_{p,i}-1\}$ be any function. For $e=\{\lambda,\mu\}$ and
$p\in D_e$ put
\[
 E_p(e;f)=\prod_{j=1}^{\ell_p(e)}
                 1_{\{f_{p,j}(\lambda)=f_{p,j}(\mu)\}},
 \qquad
 I(f)=\prod_{e\in\mathcal E}
       \left(1-\prod_{p\in D_e}(1-E_p(e;f))\right).
\]
Then $I(f)$ is the value of \eqref{eq:compatibility} for the partitions defined by the $f_{p,i}$.
A partition with $k$ blocks arises from $\fall{X}{k}$ functions, so $\sum_fI(f)=C_m(\boldsymbol X)$
by \eqref{eq:count-polynomial}. For each pair,
\[
 1-\prod_{p\in D_e}(1-E_p)
 =\sum_{\varnothing\ne H_e\subseteq D_e}
          (-1)^{|H_e|-1}\prod_{p\in H_e}E_p.
\]
Expanding the product over all pairs and fixing $H$, we must count the functions such that
$f_{p,i}(\lambda)=f_{p,i}(\mu)$ for every edge $\{\lambda,\mu\}$ of $G_{p,i}(H)$. These are the
functions that are constant on each component, so there are
$\prod_{p,i}X_{p,i}^{\kappa_{p,i}(H)}$ of them. This proves \eqref{eq:graph-polynomial} for all
positive integers $X_{p,i}$, and hence as an identity of polynomials.

Two distinct labels in the same fiber of $\rho_{p,i}$ (Proposition~\ref{prop:degree}) form a pair
with $D_e=\{p\}$ and $\ell_p(e)\ge i$. Since $H_e$ is nonempty, $H_e=\{p\}$, and the pair is
an edge of $G_{p,i}(H)$. So each of the $d_{p,i}$ fibers lies in one component, which
proves \eqref{eq:graph-bound}.

Finally, substitute \eqref{eq:graph-polynomial} into \eqref{eq:spectral-series}. The sum over $H$ is
finite, and by \eqref{eq:graph-bound} each term gives the convergent geometric series
$\sum_{g\ge0}p^{(\kappa_{p,i}(H)-m)g}=(1-p^{\kappa_{p,i}(H)-m})^{-1}$ in each gap. This
proves \eqref{eq:graph-probability}.
\end{proof}

The number $\kappa_{p,i}(H)$ is $m$ minus the rank of the Laplacian of $G_{p,i}(H)$.
To compute it one may first contract each fiber of $\rho_{p,i}$ to a point, which leaves the
graph on the $d_{p,i}$ vertices
\[
 \mathcal V_{p,i}=
 \left(\prod_{q\ne p}\{0,\ldots,q-1\}^{\alpha_q}\right)
       \times\{0,\ldots,p-1\}^{i-1},
\]
without changing the number of components.

If $m=p^\alpha$ is a prime power, every $D_e$ has one element, $\mathfrak H_m$ has one element,
and $G_{p,i}$ has $p^{i-1}$ components, so \eqref{eq:graph-probability} becomes the product formula
\begin{equation}\label{eq:pp-product}
 d_{p^\alpha}=\frac{(p^\alpha)!}{(p^\alpha)^{p^\alpha}}
         \prod_{i=1}^{\alpha}(1-p^{p^{i-1}-p^\alpha})^{-1}.
\end{equation}
This recovers \cite[Theorem~1.1]{CompanionI}. At fixed levels
the choices also count complements of a fixed prime-power tile
as in \cite[Corollary~5.3]{HWWZ2026}. For $m=6$, write $P=X_{2,1}$
and $Q=X_{3,1}$.
Six pairs of labels differ in both directions, so the sum
\eqref{eq:graph-polynomial} has $3^6=729$ terms. They add up to
\[
 C_6(P,Q)=PQ^2+P^3Q-PQ,
 \qquad d_6=\frac{937}{52514},
\]
in agreement with \cite[Section~7.2]{CompanionI}.
In the falling-factorial basis the same polynomial is
\[
 C_6(P,Q)=PQ+P\fall{Q}{2}+3\fall{P}{2}Q+\fall{P}{3}Q.
\]
The coefficients count six compatible partition families. To evaluate the strict-history
formula \eqref{eq:haar-formula}, group the labelled histories by their successive block
sizes. Each direction has one selected level, so a history ends at its first selected
transition. Before that transition every block size is divisible by the corresponding
prime. The last transition in each row below is selected, and $1^6$ denotes six singleton
blocks.
\begin{center}
\small
\begin{tabular}{@{}llrr@{}}
\toprule
Type & Successive block sizes & Histories & Weight per history\\
\midrule
$\mathsf B_1$ & $6\to3+3$ & $10$ & $1/31$\\
$\mathsf B_2$ & $6\to2+4\to1+1+2+2$ & $45$ & $1/465$\\
$\mathsf B_3$ & $6\to2+4\to2+2+2\to1^6$ & $45$ & $1/3255$\\
$\mathsf T_1$ & $6\to2+2+2$ & $15$ & $1/121$\\
$\mathsf T_2$ & $6\to3+3\to1^6$ & $10$ & $1/2420$\\
\bottomrule
\end{tabular}
\end{center}
Here $\mathsf B_i$ and $\mathsf T_j$ denote binary and ternary histories. The counts follow
from $\binom63/2=10$, $\binom62\binom42/2=45$, and $6!/((2!)^3 3!)=15$.
By \eqref{eq:strict-edge}, the binary transition weights at the block-size patterns
$6$, $2+4$, and $2+2+2$ are $1/31$, $1/15$, and $1/7$, respectively. The ternary
weights are $1/121$ at the initial partition and $1/20$ for $3+3\to1^6$.
Their products give the last column.

The numbers of compatible pairs of histories are
\[
 \begin{array}{c|rr}
  &\mathsf T_1&\mathsf T_2\\ \hline
  \mathsf B_1&60&10\\
  \mathsf B_2&90&0\\
  \mathsf B_3&45&0
 \end{array}.
\]
For a fixed $\mathsf B_1$ history, a compatible $\mathsf T_1$ history pairs its two
three-element blocks in $3!$ ways; a compatible $\mathsf T_2$ history has the same
intermediate partition. For $\mathsf B_2$, the ternary matching pairs the original
two-element block and matches the two children of the four-element block in $2!$ ways.
For $\mathsf B_3$, it consists of the three two-element parents. The pairs of types
$(\mathsf B_2,\mathsf T_2)$ and $(\mathsf B_3,\mathsf T_2)$ separate at most $5+6$
and $3+6$ of the $\binom62=15$ label pairs, respectively, so neither is compatible.
Thus \eqref{eq:haar-formula} gives
\begin{equation}
 d_6=\frac{60}{31\cdot121}+\frac{10}{31\cdot2420}
     +\frac{90}{465\cdot121}+\frac{45}{3255\cdot121}
     =\frac{937}{52514}.
 \label{eq:six-history-evaluation}
\end{equation}
The two history lists contain $100$ and $25$ elements, and compatibility leaves $205$
pairs, collected into the four terms above.

In general, for a nonempty $D\subseteq\mathcal P$ there are
\[
 N_D=\frac m2\prod_{p\in D}(p^{\alpha_p}-1)
\]
pairs $e$ with $D_e=D$, since for each label $\lambda$ there are $\prod_{p\in D}(p^{\alpha_p}-1)$
labels that differ from $\lambda$ exactly in the directions in $D$. Hence
\begin{equation}
 |\mathfrak H_m|=
 \prod_{\varnothing\ne D\subseteq\mathcal P}
       (2^{|D|}-1)^{N_D},
 \label{eq:graph-term-count}
\end{equation}
which is already $3^{210}7^{120}$ for $m=30$.

\subsection{Thirty points}\label{sec:thirty-example}
For $m=30$, put $P=X_{2,1}$, $Q=X_{3,1}$ and $Z=X_{5,1}$. At gap lengths
$(g_2,g_3,g_5)$ these variables have values $(2^{g_2},3^{g_3},5^{g_5})$, and the
modulus is $30PQZ$. The three representations lead to the same weighted count of
ordered five-tuples of complete $2\times3$ tables. We evaluate this count using the
closed classes of Appendix~\ref{app:three-primes}, with $(p,q,r,h)=(5,2,3,1)$,
and then sum over the gaps to obtain $\delta_{30}$.

In this example $[s]=\{0,\ldots,s-1\}$. A table $A=(u,v)$ has parent functions
$u:[3]\to[P]$ and $v:[2]\to[Q]$. Its six boxes are
\[
 E^A_{ij}=\{\xi_{u(j)}=i,\ \eta_{v(i)}=j\},\qquad (i,j)\in[2]\times[3],
\]
in $\Omega_0=[2]^{[P]}\times[3]^{[Q]}$. The table is \emph{complete} if these boxes
are pairwise disjoint; they then form a partition $\mathcal B(A)$ of $\Omega_0$.
We write $\mathcal A$ for the set of complete tables.

For a nonempty family $\mathcal F\subseteq\mathcal A$, its \emph{join}
$\mathcal J_0(\mathcal F)=\bigvee_{A\in\mathcal F}\mathcal B(A)$ is the finest
partition coarser than every $\mathcal B(A)$ with $A\in\mathcal F$.
Its closure $\operatorname{cl}(\mathcal F)$ consists of all complete tables whose
partitions refine $\mathcal J_0(\mathcal F)$. A nonempty family $E$ is a \emph{closed class}
if $\operatorname{cl}(E)=E$, and $c(E)=|\mathcal J_0(E)|$ counts the regions of its
join. Taking the closure leaves the join unchanged and gives the unique smallest
closed class containing $\mathcal F$.

\paragraph{Compatible partitions.}
Write a label as $(i,j,k)\in\{0,1\}\times\{0,1,2\}\times\{0,\ldots,4\}$.
For each fixed $k$, the binary and ternary gap functions form a complete $2\times3$
table $A^{(k)}$ as in Appendix~\ref{app:three-primes}. Such a table has either a common
binary parent or a common ternary parent, and the number of tables is
\[
 T=PQ^2+QP^3-PQ.
\]
This is the six-point count $C_6(P,Q)$, with its falling-factorial expansion given above.
For an ordered tuple $(A^{(0)},\ldots,A^{(4)})$, the quinary gap word is constant on each
region of the join of the five table partitions. If the join has $c$ regions, it
admits $Z^c$ assignments; different regions may receive the same word. In the partition
formula, the equality partition of this gap is a coarsening of the $c$ regions, so its
total weight is
\[
 \sum_{j=1}^c \mathrm S(c,j)\fall{Z}{j}=Z^c,
\]
where $\mathrm S(c,j)$ counts partitions of a $c$-element set into $j$ blocks.
The compatible-partition count is the sum of these weights over all $T^5$ ordered tuples.

Group the tuples by their smallest closed class. For a class of type $i$, let
$b_i$ be its size, $c_i$ its number of join regions, $n_i$ the number of such
classes among all tables, and $H_i$ the number of ordered five-tuples whose
smallest closed class is that particular class. For $P,Q\ge2$, the nine types are
\begin{center}
\begin{tabular}{@{}lrrr@{}}
\toprule
Type $i$ & $b_i$ & $c_i$ & $n_i$\\
\midrule
$S$ & $1$ & $6$ & $T$\\
$U_1$ & $Q$ & $4$ & $2PQ$\\
$U_2$ & $Q^2$ & $2$ & $P$\\
$V_1$ & $P$ & $5$ & $3QP^2$\\
$V_2$ & $P^2$ & $4$ & $3PQ$\\
$V_3$ & $P^3$ & $3$ & $Q$\\
$M_{1,1}$ & $P+Q-1$ & $3$ & $6PQ$\\
$M_{1,2}$ & $P^2+Q-1$ & $2$ & $6PQ$\\
$A$ & $T$ & $1$ & $1$\\
\bottomrule
\end{tabular}
\end{center}
The singleton class has $H_S=1$. Put
\begin{align*}
 U&=Q^5-Q,\qquad V=P^5-P,\\
 M_1&=(P+Q-1)^5-P^5-Q^5+1,\\
 M_2&=(P^2+Q-1)^5-P^{10}-Q^5+1-2M_1.
\end{align*}
Each free row of a $U_s$ class must vary across the five tables, giving $Q^5-Q$
choices; hence $H_{U_s}=U^s$. Similarly $H_{V_t}=V^t$.
For $M_{1,1}$, subtract the tuples contained in its $U_1$ and $V_1$ parts, adding
back the constant tuple, to obtain $H_{M_{1,1}}=M_1$. For $M_{1,2}$, remove the
tuples contained in its pure parts and then those whose smallest class is one of its
two proper mixed subclasses,
giving $H_{M_{1,2}}=M_2$.
Finally, $H_A$ is $T^5$ minus the contributions from all proper closed classes.

Collecting the weights $n_iH_iZ^{c_i}$ gives
\begin{equation}
 C_{30}(P,Q,Z)=\sum_{j=1}^6 A_j(P,Q)Z^j,
 \label{ex30c:polynomial}
\end{equation}
where
\begin{align}
 A_6&=T,& A_5&=3QP^2V,\notag\\
 A_4&=2PQU+3PQV^2,&A_3&=QV^3+6PQM_1,\notag\\
 A_2&=PU^2+6PQM_2,&A_1&=T^5-\sum_{j=2}^6 A_j.
 \label{ex30c:coefficients}
\end{align}
These are polynomial identities, and therefore also give the values at $P=1$
or $Q=1$. Expanding \eqref{ex30c:polynomial} yields $104$ nonzero monomials.
At $P=2$, $Q=3$, the intermediate values are
\[
 T=36,\quad U=240,\quad V=30,\quad M_1=750,\quad M_2=5010,
\]
so
\begin{equation}
 \begin{aligned}
 C_{30}(2,3,Z)={}&36Z^6+1080Z^5+19080Z^4\\
 &+108000Z^3+295560Z^2+60042420Z.
 \end{aligned}
 \label{ex30c:specialization}
\end{equation}
In particular, $C_{30}(2,3,5)=336963600$ and
$C_{30}(2,3,1)=60466176=36^5$.
For this same $B_S$, Lanzarotto~\cite[pp.~79, 84]{Lanzarotto2022} found
$303360$ translation classes of aperiodic complements. Each class has $900$ members.
Adding the $63939600$ periodic complements counted in Appendix~\ref{app:computations}
gives $900\cdot303360+63939600=336963600$.

Here $I_2=I_3=I_5=\{2\}$, so $C_{30}(2,3,5)$ counts the $30$-element subsets
$A$ of $\Z/900\Z$ satisfying \mbox{$\Phi_{d^2}\mid A(X)$} for every divisor $d>1$ of $30$.
Tan and Zhang~\cite[equation~(1) and Appendix~A.1]{TZ2026} impose the additional
condition $\Phi_{30}\mid A(X)$. Their family $\mathcal E(2,3,5)$ comprises
$1834800$ of these $336963600$ sets.

\paragraph{Strict Haar histories.}
For $m=30$, each direction $p\in\{2,3,5\}$ has one selected level. A history
$\tau\in\mathcal H_p$ therefore ends at its first selected transition.
If $\tau$ has $\ell(\tau)$ strict transitions and the successive waiting times are
$a_1,\ldots,a_{\ell(\tau)}$, then the gap preceding that selected level is
\[
 g_p=\ell(\tau)-1+\sum_{j=1}^{\ell(\tau)}a_j.
\]
Recording this gap with a variable $0\le z\le1$ refines the history weight to
\begin{equation}
 \mathcal W_p(\tau;z)
 =z^{\ell(\tau)-1}
   \prod_{(P',Q')\text{ a step of }\tau}
   \frac{t_p(P',Q')}{1-z w_p(P')}.
 \label{ex30h:marked-weight}
\end{equation}
Each denominator sums the waiting times before its transition; the power of $z$
records the unselected strict transitions. At $z=1$ this is $W_p(\tau)$.
For $\boldsymbol z=(z_2,z_3,z_5)\in[0,1]^3$, the generating function of the compatible
history probabilities is
\begin{equation}
 \Psi(\boldsymbol z)
 =\sum_{\boldsymbol\tau\in\mathcal H_2\times\mathcal H_3\times\mathcal H_5}
    \mathcal J(\boldsymbol\tau)
    \prod_{p\in\{2,3,5\}}\mathcal W_p(\tau_p;z_p),
 \qquad \delta_{30}=\Psi(1,1,1).
 \label{ex30h:history-generating}
\end{equation}

We evaluate this sum by grouping the digit assignments according to their gaps
and selected digits. Fix $(g_2,g_3,g_5)$ and put $P=2^{g_2}$, $Q=3^{g_3}$,
$Z=5^{g_5}$. The selected digits of a successful sample give a bijection from
the $30$ labels to $\{0,1\}\times\{0,1,2\}\times\{0,\ldots,4\}$.
There are $30!$ such assignments out of $30^{30}$ equally likely assignments.
Conditional on one of them, the gap words remain independent and uniform.
Compatibility requires the five classes of the selected $5$-digit to form complete
tables. If their common coarsening has $c$ regions, the $5$-gap word must be
constant on each region, giving $Z^c$ assignments. The full collection of gap words has $(PQZ)^{30}$ possible assignments. Summing over the
table tuples therefore gives
\begin{equation}
 [z_2^{g_2}z_3^{g_3}z_5^{g_5}]\Psi(\boldsymbol z)
 =B_{30}\,\frac{C_{30}(2^{g_2},3^{g_3},5^{g_5})}
                 {2^{30g_2}3^{30g_3}5^{30g_5}}.
 \label{ex30h:coefficient}
\end{equation}
Write the polynomial obtained above as
$C_{30}(P,Q,Z)=\sum_{u,v,w}a_{uvw}P^uQ^vZ^w$.
Summing the geometric series in each gap gives
\begin{equation}
 \Psi(\boldsymbol z)
 =B_{30}\sum_{u,v,w}
 \frac{a_{uvw}}
 {(1-z_2 2^{u-30})(1-z_3 3^{v-30})(1-z_5 5^{w-30})}.
 \label{ex30h:history-evaluation}
\end{equation}
The bounds $u\le15$, $v\le10$, $w\le6$ make all these series converge for
$0\le z_2,z_3,z_5\le1$. Substituting $z_2=z_3=z_5=1$ evaluates the strict-history
sum using the $104$ coefficients $a_{uvw}$ and gives the value in
\eqref{eq:delta-thirty-exact}.

The histories with one strict transition in every direction give a separate
check of the weights. Their compatible triples number $30!/(2!3!5!)$, and
their individual transition weights are $p!/(p^{30}-p)$ in direction $p$.
Their total contribution is
\[
 \frac{30!}{(2^{30}-2)(3^{30}-3)(5^{30}-5)}
 =\frac{B_{30}}{(1-2^{-29})(1-3^{-29})(1-5^{-29})}.
\]

\paragraph{Graph inclusion--exclusion.}
We collect the terms of \eqref{eq:graph-polynomial} by fixing the gap functions in
directions $2$ and $3$ on $\mathcal L=[2]\times[3]\times[5]$.

Among the six labels with selected $5$-digit $k$, a pair differing
only in the $2$-digit must have the same binary gap word; the analogous statement holds
in direction $3$. The parent functions therefore have the form
$u_k:[3]\to[P]$, $v_k:[2]\to[Q]$. These six labels contribute a nonzero compatibility
indicator precisely when they form a complete table $A^{(k)}$. Its boxes
$E^{A^{(k)}}_{ij}\subseteq\Omega_0$ form the partition $\mathcal B(A^{(k)})$.

For labels in different tables, let $s_e$ be the indicator that their boxes in $\Omega_0$
are disjoint. The factor for this pair in the inclusion--exclusion product reduces to
\[
 s_e+(1-s_e)\,1_{\{f_5(\lambda)=f_5(\mu)\}}.
\]
Consequently only overlapping boxes require equality of the $5$-gap words.
Let $K$ be the graph on the $30$ labels, with an edge for each pair of overlapping boxes.
The unions of boxes within its connected components are exactly the regions of
$\bigvee_{k=0}^4\mathcal B(A^{(k)})$: intersecting blocks must lie in the same region of every
common coarsening, and the component unions themselves form a common coarsening.
Thus its component count is $c(\operatorname{cl}\{A^{(0)},\ldots,A^{(4)}\})$.
Assigning one $5$-gap word to each component gives
\begin{equation}
 C_{30}(P,Q,Z)
 =\sum_{(A^{(0)},\ldots,A^{(4)})\in\mathcal A^5}
    Z^{c(\operatorname{cl}\{A^{(0)},\ldots,A^{(4)}\})}.
 \label{ex30g:tuple-sum}
\end{equation}
Grouping the tuples by their smallest closed class gives the nine-type sum obtained
from the compatible partitions. In particular, $A_k(P,Q)$ counts the ordered tuples
whose overlap graph has $k$ components. This performs the cancellations in the graph
expansion before the final gap-word assignments are counted.

For $P=2$, $Q=3$, these sums can also be evaluated on the six cells of a reference table
$A$. Let $\kappa(A,B)$ be the partition generated by identifying reference cells that
meet a common box of $B$. An overlap between boxes of two additional tables is mediated
by a reference cell containing a point of their intersection, so these induced joins
preserve the graph components. Let $v_{A,r}(\pi)$ count the ordered $r$ additional tables whose induced partitions
have join $\pi$. Starting from $v_{A,0}(\pi)=1$ for the discrete partition and zero otherwise,
the update is
\[
 v_{A,r+1}(\pi)
 =\sum_{\substack{B\in\mathcal A,\ \sigma\\
                  \sigma\vee\kappa(A,B)=\pi}}v_{A,r}(\sigma).
\]
After four updates, the coefficient of $Z^k$ is
$\sum_{A\in\mathcal A}\sum_{|\pi|=k}v_{A,4}(\pi)$. The resulting component counts are
\[
 \begin{array}{c|rrrrrr}
  \text{components}&6&5&4&3&2&1\\ \hline
  \text{ordered tuples}&36&1080&19080&108000&295560&60042420
 \end{array}.
\]
They sum to $36^5=60466176$. Weighting the columns by $Z^6,Z^5,\ldots,Z$ gives
$C_{30}(2,3,5)=336963600$ when $Z=5$. Applying \eqref{eq:graph-probability} to the
collected monomials gives the full level sum below.

\paragraph{The full probability.}
The six coefficient polynomials in \eqref{ex30c:coefficients} specify all $104$
nonzero monomials $a_{uvw}P^uQ^vZ^w$. Summing their gap contributions gives
\begin{equation}
 \delta_{30}=B_{30}\sum_{u,v,w}
 \frac{a_{uvw}}
 {(1-2^{u-30})(1-3^{v-30})(1-5^{w-30})},
 \qquad B_{30}=\frac{30!}{30^{30}}.
 \label{ex30c:probability}
\end{equation}
For example, $A_6(P,Q)Z^6=(PQ^2+QP^3-PQ)Z^6$ contributes
\[
 \frac{B_{30}}{1-5^{-24}}
 \left[\frac1{(1-2^{-29})(1-3^{-28})}
       +\frac1{(1-2^{-27})(1-3^{-29})}
       -\frac1{(1-2^{-29})(1-3^{-29})}\right].
\]
The same evaluation of $A_1,\ldots,A_5$ completes the sum in
\eqref{ex30c:probability}. The exact fraction is recorded in
Appendix~\ref{app:computations}, equation~\eqref{eq:delta-thirty-exact}.
The computation gives
\begin{equation}
 \delta_{30}\approx1.288355415366986640779379309825591247\times10^{-12}.
 \label{eq:delta-thirty-decimal}
\end{equation}

\section{Comparison with finite intervals}
\label{sec:window}

There are two sources of error. Sampling without replacement costs
us the probability of a collision. Even before conditioning, some
residue classes in the window can have one more representative
than others. A coupling is enough for convergence. To see the
fluctuations we keep the exact class lengths.

Write $N_m^{\mathrm{CM}}(W)=\binom Wm P_m^{\mathrm{CM}}(W)$. We first
derive all estimates for this count and the digit probability $d_m$.
The identification with $N_m(W)$ and $\delta_m$ uses
Theorem~\ref{thm:characterization} only at the end.

\begin{theorem}
\label{thm:cm-window}
Let $W\ge m\ge2$, and let $K_p\ge0$ be integers for $p\in\mathcal P$. Put $Q=\prod_p p^{K_p}$,
$s=W\bmod Q$, and
\begin{equation}
 \varepsilon_m(W,\boldsymbol K)=
 1-\frac{\fall{W}{m}}{W^m}
 +\frac{m\,s(Q-s)}{QW}
 +\sum_{p\in\mathcal P}\min\left\{
      \binom m2p^{-K_p},\ \binom mp p^{-(p-1)K_p}\right\}.
 \label{eq:window-error}
\end{equation}
Then
\begin{equation}
 |P_m^{\mathrm{CM}}(W)-d_m|\le\varepsilon_m(W,\boldsymbol K).
 \label{eq:cm-window-bound}
\end{equation}
In particular $P_m^{\mathrm{CM}}(W)\to d_m$, and therefore, by
Theorem~\ref{thm:characterization}, $|P_m(W)-d_m|\le\varepsilon_m(W,\boldsymbol K)$ and
$\delta_m=d_m$.
\end{theorem}
\begin{proof}
Choose $m$ independent integers uniformly in the window. Conditioning
on distinctness changes the probability of any event by at most
$1-\fall Wm/W^m$, the probability of a collision. Of the $Q$
residue classes, $s$ have one extra representative. Their total
excess over the uniform law is $s(Q-s)/(QW)$. This is the total
variation distance, so a maximal coupling for each draw incurs
a mismatch with probability at most $ms(Q-s)/(QW)$ in all.

Uniform residues modulo $Q$ give independent prefixes of depths
$K_p$ by the Chinese remainder theorem. Extend them by independent
Haar digits. If $p$ labels have the same prefix at $p$, some pair
agrees, at cost at most $\binom m2 p^{-K_p}$. Alternatively choose
the $p$ labels and require the last $p-1$ to match the first, at
cost at most $\binom mp p^{-(p-1)K_p}$. Denote this event of a
common prefix among some $p$ labels by $E_p$.

When the residues agree and none of the $E_p$ occurs, every occupied prefix block at
depth $K_p$ in either sample has fewer than $p$ labels. Hence \eqref{eq:balance}
excludes selected levels above $K_p$, and Lemma~\ref{lem:capacity}(2) excludes primes
outside $\mathcal P$. Every candidate mixed order in \eqref{eq:orders} now divides $Q$,
so the common residues determine all the CM conditions. For a successful list $S$,
Proposition~\ref{prop:complement} forces the residues modulo $n(S)\mid Q$ to be distinct,
and thus the integer sample is distinct as well. Summing the bounds for the mismatch
and the events $E_p$, and including the conditioning error, gives \eqref{eq:cm-window-bound}.

Letting first $W\to\infty$ and then all $K_p\to\infty$ gives $P_m^{\mathrm{CM}}(W)\to d_m$.
\end{proof}

Together with Theorem~\ref{thm:rational}, Theorem~\ref{thm:cm-window} proves
Theorem~\ref{thm:main}.

\subsection{The canonical modulus in a finite window}\label{sec:windowprofile}
The count bound in Lemma~\ref{lem:count} below depends only on the
classification in Section~\ref{sec:classification}. It extends the
modulus estimates of \cite[Section~5]{CompanionI} to every fixed
cardinality. We use these estimates to expand the finite-window
count through order $\sigma-1$ after normalization, where $\sigma$
is the tail exponent defined below.
Use the level lists $S$ of Section~\ref{sec:levels}, and set
\[
 \mu(S)=\frac{m!R(S)}{n(S)^m},\quad
 \mathcal H_m(t)=\sum_{n(S)>t}\mu(S),\quad
 \mathcal M_m(s)=\sum_S n(S)^s\mu(S),\quad
 \sigma=m-\frac m{P^-(m)}.
\]
Thus $\sum_S\mu(S)=d_m$. These are the unconditioned success masses
in the digit model.

\begin{proposition}\label{prop:alltail}
For fixed $m\ge2$, $\mathcal H_m(t)\asymp_m t^{-\sigma}$ as $t\to\infty$.
For real $s\ge0$, $\mathcal M_m(s)$ is finite exactly when $s<\sigma$.
In this range
\[
 \mathcal M_m(s)=m^s B_m\sum_{\boldsymbol u} A_{\boldsymbol u}
                  \prod_{p,i}(1-p^{u_{p,i}+s-m})^{-1}.
\]
\end{proposition}
\begin{proof}
The slowest decay comes from the last gap at the smallest prime.
We sum that gap first so that the remaining geometric series still
converge at the critical exponent.
Write $p_0=P^-(m)$, $j_0=(p_0,\alpha_{p_0})$, and
$D_{p,i}=m-d_{p,i}$. Lemma~\ref{lem:count} gives
\[
 \mu(S)\le B_m\prod_{p,i}p^{-D_{p,i}g_{p,i}},
\]
with equality when only one gap is positive. The unique minimum is
$D_{j_0}=\sigma$. For fixed other gaps put
$Y=\prod_{(p,i)\ne j_0}p^{g_{p,i}}$. The tail of the sum over the
remaining gap is bounded by
\[
 \sum_{p_0^g>t/(mY)} p_0^{-\sigma g}
 \le\frac{(mY/t)^\sigma}{1-p_0^{-\sigma}} .
\]
All other geometric sums now have strictly positive decay exponents
$D_{p,i}-\sigma$. For the lower bound take the other gaps zero and
the smallest $g$ with $p_0^g>t/m$. Its mass is at least
$B_m(mp_0^{-1}/t)^\sigma$ for $t\ge m$. The same one-gap series
diverges after weighting by $n(S)^s$ when $s\ge\sigma$.
For $s<\sigma$, Proposition~\ref{prop:degree} permits absolute summation
of each monomial and gives the formula.

\end{proof}

\subsection{Correction terms and their limiting distribution}\label{sec:windowlaw}

Let $K_m=\prod_{p\mid m}\Z_p$, with $p$ prime, and view $W$ as a
diagonal element of $K_m$. For $x\in K_m$ write $r_n(x)\in[0,n-1]$
for the integer represented by $x$ modulo $n=n(S)$ and put
\[
 h_{n,x}(a)=n\,\mathbf1_{\{0\le a<r_n(x)\}}-r_n(x),
 \qquad 0\le a<n .
\]
Let $\mathcal C_S$ be the canonical sets at $S$, and $e_j$ the elementary
symmetric polynomial of degree $j$. Define
\begin{equation}\label{eq:profile}
 D_{m,j}(x)=\sum_S\frac{m!}{n(S)^m}\sum_{C\in\mathcal C_S}
              e_j\big((h_{n(S),x}(a))_{a\in C}\big)
       \qquad(0\le j<\sigma).
\end{equation}
Each finite-level summand is locally constant.
The integer $W$ determines one residue for each $n(S)$. These
residues are compatible as $S$ varies because they come from the
same endpoint. The compact group $K_m$ keeps this dependence.
We use the natural diagonal embedding of the integers into $K_m$.

\begin{theorem}\label{thm:allwindows}
All conclusions hold for the CM class on replacing $N_m$ by
$N_m^{\mathrm{CM}}$, $P_m$ by $P_m^{\mathrm{CM}}$ and $\delta_m$ by $d_m$.
For all integer tiles they follow using Theorem~\ref{thm:characterization}.
For each fixed $m\ge3$ the functions in \eqref{eq:profile} are continuous,
with $D_{m,0}=\delta_m$, $D_{m,1}=0$. For integers $W\ge m$,
\begin{equation}\label{eq:profile-series}
 \frac{m!N_m(W)}{W^m}
 =\sum_{0\le j<\sigma}\frac{D_{m,j}(W)}{W^j}
       +O_m(W^{-\sigma}\log W),\qquad
 N_m(W)=\binom Wm P_m(W).
\end{equation}
In particular
\[
 P_m(W)=\delta_m+\binom m2\frac{\delta_m}{W}+
 \begin{cases}
 O_m(W^{-2}\log W),&m=3,4,\\
 O_m(W^{-2}),&m\ge5.
 \end{cases}
\]
For $m\ge5$ put $c=\binom m2$, $\kappa=m(m-1)(m+1)(3m-2)/24$.
The complete set of subsequential limits of
$W^2(P_m(W)-\delta_m-c\delta_m/W)$ is
\[
 \kappa\delta_m+D_{m,2}(K_m).
\]
The empirical distribution for $m\le W\le X$ converges weakly to the law
of $\kappa\delta_m+D_{m,2}(x)$ for Haar-uniform $x\in K_m$. This law
has positive variance.
\end{theorem}

\begin{proof}
We work with the CM count throughout the proof. A translation
averages away the linear error at each modulus. The quadratic
errors retain the common endpoint $W$, and this dependence
determines their limiting law.

\emph{Convergence and cancellation.}
Since $|h_{n,x}|\le n$, the absolute sum at degree $j$ is bounded
uniformly by $\binom mj\mathcal M_m(j)$. This proves continuity by
uniform convergence. The constant term is the total mass. For the
linear term, translating a canonical set preserves its levels. Hence
every residue occurs equally often in $\mathcal C_S$, and
$\sum_{a\bmod n}h_{n,x}(a)=0$.

\emph{Lifting into the window.}
For fixed $S$, residue $a$ has $(W+h_{n,W}(a))/n$ representatives.
For each canonical set these representatives can be chosen
independently. Multiplying the resulting count by $m!/W^m$ gives
the contribution
\[
 F_S(W)=\frac{m!}{n^m}\sum_{C\in\mathcal C_S}
              \prod_{a\in C}(1+h_{n,W}(a)/W)
\]
to the left side of \eqref{eq:profile-series}.
By Proposition~\ref{prop:complement} every lift is admissible, and
different level lists give disjoint sets. For $n\le W$ the discarded terms
are bounded by $2^m\mu(S)(n/W)^\sigma$.
Proposition~\ref{prop:alltail} and partial summation give
\[
 \sum_{n(S)\le W}n(S)^\sigma\mu(S)=O_m(\log W),\qquad
 \sum_{n(S)>W}n(S)^j\mu(S)=O_m(W^{j-\sigma})\quad(0\le j<\sigma).
\]
For $W<n\le2W$, $0\le F_S(W)\le2^m\mu(S)$ since each residue has at
most one representative. For $n>2W$, the required zero at a primitive
$n$th root is impossible since all $W$ points of the window map into an open
semicircle. These estimates control both the missing part of the
coefficient sums and all the actual lifts with $n>W$, proving
\eqref{eq:profile-series}.

\emph{The distribution of the error.}
Expanding $\prod_{i=0}^{m-1}(1-i/W)^{-1}$ gives first coefficient
$c=\sum_i i$ and second coefficient
$(c^2+\sum_i i^2)/2=\kappa$. Multiplying by this expansion gives
the stated correction and, for $\sigma>2$, a rescaled remainder
$\kappa\delta_m+D_{m,2}(W)+o(1)$.

By the Chinese remainder theorem the integers visit every class of
each finite quotient of $K_m$ with equal frequency. Locally constant
functions on these quotients uniformly approximate continuous functions
on $K_m$. Thus the diagonal sequence of endpoints is equidistributed for Haar measure.
Applying this to continuous functions of $D_{m,2}$ proves the asserted
weak convergence. Every nonempty open subset has positive Haar measure
and is visited infinitely often. Hence every value of the continuous
profile is approached by a subsequence, and compactness excludes
any other limits.

\emph{Nondegeneracy.}

Finally $D_{m,2}(0)=0$. At $x=1$ the vector $h_{n,1}$ has entries $-1$
except at zero, where the entry is $n-1$. In a uniform canonical set
the probability of containing zero is $m/n$. Its mean second symmetric
polynomial is therefore $c-(m/n)n(m-1)=-c$, so
$D_{m,2}(1)=-c\delta_m$. This proves positive variance. The two limits
are attained along $(\prod_{p\mid m}p)^k$ and one more than this
value. Theorem~\ref{thm:characterization} now gives the assertions
for all tiles.
\end{proof}

For $m=3,4$ the second moment diverges. In these two cases
\cite[Theorem~1.5]{CompanionI} describes both the limit points of the
logarithmically normalized error and its limit in probability
for a uniformly chosen length.

For the thirty-point example of Section~\ref{sec:thirty-example},
$\sigma=15$ and $P_{30}(W)/\delta_{30}=1+435/W+O(W^{-2})$,
where $\delta_{30}$ is the fraction in \eqref{eq:delta-thirty-exact}.
In particular, $W^2(P_{30}(W)/\delta_{30}-1-435/W)$ tends to
$98\,890$ along $W=30^k$ and to $98\,455$ along $W=30^k+1$.

\section{Primes and explicit families of tiles}
\label{sec:tiles}

We use the prime case of the prime-power formula and construct a family of tiles for
each prime divisor of an arbitrary cardinality.
Put
\[
 f(x)=\frac1{x^{x-1}-1}\qquad(x\ge2).
\]

\begin{theorem}
\label{thm:tiles}
For every prime $p$, the limit $\delta_p$ exists and
\begin{equation}
 \delta_p=\frac{p!}{p^p-p},\qquad
 R_p=f(p).
 \label{eq:prime-value}
\end{equation}
For every $m\ge2$ and every prime $q\mid m$,
\begin{equation}
 R_m\ge\frac1{q^{m-m/q}-1}.
 \label{eq:tiles-lower}
\end{equation}
If $m$ is composite and $q$ is its least prime factor, then
\begin{equation}
 R_m\ge\frac1{q^{m-m/q}-1}
 \ge\frac1{m^{(m-\sqrt m)/2}-1}>f(m).
 \label{eq:composite}
\end{equation}
For every odd prime $p$,
\begin{equation}
 R_{p-1}>R_p<R_{p+1}.
 \label{eq:valley}
\end{equation}
\end{theorem}

\begin{proof}
Taking $\alpha=1$ in \eqref{eq:pp-product} gives
\eqref{eq:prime-value}. With $p$ labels and a single selected level
$t+1$, the box criterion forces all digits below it to agree and the
selected digits to be distinct. The reduced sets are therefore
\begin{equation}
 \{r,r+p^t,\ldots,r+(p-1)p^t\},
 \qquad t\ge0,\quad 0\le r<p^t .
 \label{eq:prime-pattern}
\end{equation}
Now write $m=qs$ with $q$ prime and $s\ge1$, allowing $q\mid s$.
Apply \eqref{eq:prime-pattern} with $p=q$ independently in the $s$
classes modulo $s$, using the same $t$ in all classes. For $t\ge0$ put
$n_t=mq^t=sq^{t+1}$, and for each function $f:\{0,\ldots,s-1\}\to\{0,\ldots,q^t-1\}$ let
\begin{align}
 A_{t,f}&=\{j+sf(j)+sq^td:0\le j<s,\ 0\le d<q\}
                       \subseteq\mathbb Z/n_t\mathbb Z,
                       \label{eq:construction}\\
 D_t&=\{sb:0\le b<q^t\}.\label{eq:tile-complement}
\end{align}
Different $j$ give different residues modulo $s$, and for fixed $j$ the $q$ elements are
distinct, so $|A_{t,f}|=m$. The elements of $A_{t,f}+D_t$ congruent to $j$ modulo $s$ are
$j+s(f(j)+q^td+b)$, and as $(d,b)$ varies, $f(j)+q^td+b$ runs through every residue modulo
$q^{t+1}$ once. Hence
\begin{equation}
 A_{t,f}\oplus D_t=\mathbb Z/n_t\mathbb Z,
 \label{eq:direct-tiling}
\end{equation}
and every $m$-element integer set whose residues form $A_{t,f}$ tiles $\Z$
with complement $D_t+n_t\Z$. The set $A_{t,f}$ determines $f$, so there are $K_t=q^{ts}=q^{tm/q}$
such sets. Let $\mathcal E_t$ be the event that the residues of the random subset of
$\{0,\ldots,W-1\}$ modulo $n_t$ are distinct and form some $A_{t,f}$.

Let $q^\alpha\Vert m$. The selected $q$-levels of a set in $\mathcal E_t$ are
\begin{equation}
 1,\ldots,\alpha-1,\quad\alpha+t.
 \label{eq:forced}
\end{equation}
Indeed, $q^{\alpha-1}\mid s$. For $1\le h\le\alpha-1$, the element
$j+sf(j)+sq^td$ is congruent to $j$ modulo $q^h$, and as $j$ runs through $\{0,\ldots,s-1\}$
each residue modulo $q^h$ occurs equally often, so \eqref{eq:balance} holds at level $h$.
At a primitive $q^{\alpha+t}$th root of unity $\zeta$, the element $\zeta^{sq^t}$ has order
$q$, so the mask has the factor $\sum_{d=0}^{q-1}\zeta^{sq^td}=0$ for each $j$. All these
orders divide $n_t$, so the divisibilities hold for every choice of integer representatives.
If $\mathcal E_t$ and $\mathcal E_u$ both occurred with $t\ne u$, the set would have
$\alpha+1$ selected $q$-levels, which contradicts Lemma~\ref{lem:capacity}(2). So the events
$\mathcal E_t$ are disjoint, and each of them implies that the set tiles $\Z$.

For fixed $t$, each of the $m$ distinct residues of $A_{t,f}$ has
$W/n_t+O(1)$ representatives. Multiplying the choices and
summing over the $K_t$ disjoint residue sets gives
\[
 \lim_{W\to\infty}\Pr(\mathcal E_t)
   =\frac{m!q^{tm/q}}{(mq^t)^m}=B_mq^{-t(m-m/q)}.
\]
For every $T$ the events $\mathcal E_0,\ldots,\mathcal E_T$ are disjoint, so
\[
 \delta_m\ge B_m\sum_{t=0}^Tq^{-t(m-m/q)},
\]
and letting $T\to\infty$ gives $\delta_m/B_m\ge(1-q^{-(m-m/q)})^{-1}$, which is
\eqref{eq:tiles-lower}.

If $m$ is composite and $q$ is its least prime factor, then $q\le\sqrt m$ and
$m/q\ge\sqrt m$, so
\[
 q^{m-m/q}\le(\sqrt m)^{m-\sqrt m}
       =m^{(m-\sqrt m)/2}<m^{m-1},
\]
and \eqref{eq:composite} follows from \eqref{eq:tiles-lower}. If $p$ is an odd prime, then $p-1$ and
$p+1$ are even, and \eqref{eq:tiles-lower} with $q=2$ gives
$R_{p\pm1}\ge(2^{(p\pm1)/2}-1)^{-1}\ge(2^{(p+1)/2}-1)^{-1}$. Since
$2^{(p+1)/2}\le2^{p-1}<p^{p-1}$, this exceeds $R_p=f(p)$ and proves
\eqref{eq:valley}.
\end{proof}

\begin{corollary}
\label{cor:finite-valleys}
For every odd prime $p$ there is $W_0(p)$ such that for all $W\ge W_0(p)$,
\[
 \frac{P_{p-1}(W)}{B_{p-1}}>
 \frac{P_p(W)}{B_p}<\frac{P_{p+1}(W)}{B_{p+1}}.
\]
\end{corollary}
\begin{proof}
Apply Theorem~\ref{thm:cm-window} to $p-1,p,p+1$ and use the strict
limit inequalities in \eqref{eq:valley}.

\end{proof}

Composite numbers can also be local minima of $R_m$.
Equation~\eqref{eq:pp-product} gives
\[
 R_9=\frac1{(1-3^{-8})(1-3^{-6})}-1
     =\frac{7289}{4775680}<\frac18=R_3,
\]
while \eqref{eq:tiles-lower} gives $R_8\ge1/15$ and $R_{10}\ge1/31$.
Since $R_9<1/31$, we have $R_8>R_9<R_{10}$.

\section{Rational bounds}
\label{sec:bounds}

The forced fibers in Proposition~\ref{prop:degree} extend the count and probability
bounds of \cite[Lemma~6.1 and Proposition~6.2]{CompanionI} to every factorization of $m$. These bounds yield the parity and
least-prime estimates and certify the finite comparisons in Section~\ref{sec:values}.

\begin{lemma}
\label{lem:count}
For positive integers $X_{p,i}$,
\begin{equation}
 C_m(\boldsymbol X)\le\prod_{(p,i)\in J}X_{p,i}^{d_{p,i}}.
 \label{eq:count-upper}
\end{equation}
If $X_{q,j}=1$ for all $(q,j)\ne(p,i)$, then $C_m(\boldsymbol X)=X_{p,i}^{d_{p,i}}$.
\end{lemma}
\begin{proof}
By Theorem~\ref{thm:classification}, $C_m(\boldsymbol X)$ is the number of families of gap
functions $f_{p,i}:\mathcal L\to\{0,\ldots,X_{p,i}-1\}$ whose partitions are compatible.
By Proposition~\ref{prop:degree}, each $f_{p,i}$ in such a family is constant on the $d_{p,i}$
fibers of $\rho_{p,i}$, which gives \eqref{eq:count-upper}.

Now let all alphabets except the one at $(p,i)$ have one element, and let $f_{p,i}$ be any
function that is constant on the fibers of $\rho_{p,i}$. Let $\lambda\ne\mu$. If
$\lambda_q\ne\mu_q$ for some $q\ne p$, then $E_q(\lambda,\mu)=1$, since all gap functions in
direction $q$ are constant. Otherwise $\lambda_p\ne\mu_p$. If $\ell_p(\lambda,\mu)<i$, then
$E_p(\lambda,\mu)$ involves only constant gap functions and equals $1$. If
$\ell_p(\lambda,\mu)\ge i$, then $\lambda$ and $\mu$ lie in the same fiber of $\rho_{p,i}$, so
again $E_p(\lambda,\mu)=1$. Hence all $X_{p,i}^{d_{p,i}}$ such functions give compatible
families.
\end{proof}

For $m\ge2$ define the positive rational numbers
\begin{equation}
 t_{p,i}=\frac{1}{p^{m-d_{p,i}}-1},\qquad
 L_m=\sum_{(p,i)\in J}t_{p,i},\qquad
 U_m=\prod_{(p,i)\in J}(1+t_{p,i})-1.
 \label{eq:bounds-definition}
\end{equation}

\begin{theorem}
\label{thm:bounds}
For every $m\ge2$,
\begin{equation}
 \displaystyle
 0<L_m\le R_m\le U_m.
 \label{eq:bounds-formula}
\end{equation}
If $m$ is a prime power, then $R_m=U_m$, and if $m$ is prime, then $L_m=U_m$.
\end{theorem}
\begin{proof}
All terms of \eqref{eq:spectral-series} are nonnegative. Applying \eqref{eq:count-upper}
to each term, and using $d_{p,i}<m$,
\[
 \frac{d_m}{B_m}
 \le\prod_{p,i}\sum_{g\ge0}p^{(d_{p,i}-m)g}
 =\prod_{p,i}(1+t_{p,i}).
\]
For the lower bound, keep only the terms in which at most one gap length is positive.
By the second part of Lemma~\ref{lem:count},
\[
 \frac{d_m}{B_m}
 \ge1+\sum_{p,i}\sum_{g\ge1}p^{(d_{p,i}-m)g}
 =1+\sum_{p,i}t_{p,i}.
\]
For $m=p^\alpha$, equation~\eqref{eq:pp-product} gives
$1+R_m=\prod_{i=1}^\alpha(1+t_{p,i})$. If $m$ is prime, $J$ has one element and $L_m=U_m$.
\end{proof}

The term $t_{q,\alpha_q}=(q^{m-m/q}-1)^{-1}$ of $L_m$ is the lower bound \eqref{eq:tiles-lower}.
We write
\[
 M_m=\frac{L_m+U_m}2,\qquad \eta_m=\frac{U_m-L_m}{L_m}.
\]
Then
\begin{equation}
 \frac{|M_m-R_m|}{R_m}\le\frac{\eta_m}{2},\qquad
 0\le\log_{10}U_m-\log_{10}L_m\le\frac{\eta_m}{\log 10}.
 \label{eq:enclosure-error}
\end{equation}
Indeed, the midpoint error is at most $(U_m-L_m)/2$, and
$\log(U_m/L_m)=\log(1+\eta_m)\le\eta_m$. Also, $U_a<L_b$ implies $R_a<R_b$.

\subsection{Odd and even cardinalities}

\begin{theorem}\label{thm:alternation}
For every odd $m\ge3$,
\begin{equation}
 U_m<\frac{1}{2^{(m+1)/2}-1}
       \le\min\{L_{m-1},L_{m+1}\}.
 \label{eq:global-order}
\end{equation}
Consequently $R_m$ has a strict local minimum at every odd $m\ge3$
and a strict local maximum at every even $m\ge4$.
\end{theorem}
\begin{proof}
One binary gap at either neighboring size already supplies a
lower bound. We compare it with the product bound obtained by
allowing every gap of the odd size to vary independently.
Let $m\ge3$ be odd, and put $h=\sum_{p\mid m}\alpha_p$ and $x=3^{-2m/3}$.
All prime factors of $m$ are at least $3$, so $m\ge3^h\ge3h$. Also $d_{p,i}\le m/p\le m/3$,
so $p^{-(m-d_{p,i})}\le x$, and
\[
 1+U_m=\prod_{p,i}\bigl(1-p^{-(m-d_{p,i})}\bigr)^{-1}
       \le(1-x)^{-h}.
\]
Let $F(m)=(m/3)3^{-2m/3}2^{(m+1)/2}$. Then $F(3)=4/9$, and for odd $m\ge3$
\[
 \frac{F(m+2)}{F(m)}=\frac{m+2}{m}\cdot\frac{2}{3^{4/3}}
 <\frac53\cdot\frac24<1.
\]
Hence $hx\le(m/3)x<2^{-(m+1)/2}$, and since $(1-x)^h\ge1-hx$,
\[
 U_m\le(1-hx)^{-1}-1=\frac{hx}{1-hx}
       <\frac{1}{2^{(m+1)/2}-1}.
\]
For even $n$, the term $t_{2,\alpha_2}$ of $L_n$ equals $(2^{n/2}-1)^{-1}$. Taking $n=m\pm1$
gives the second inequality in \eqref{eq:global-order}. By Theorem~\ref{thm:bounds},
\eqref{eq:global-order} gives $R_m<\min\{R_{m-1},R_{m+1}\}$
for odd $m\ge3$; applied to $n-1$ and $n+1$ it gives the local maximum at even $n\ge4$.
\end{proof}

Put $d_1=\delta_1=B_1=1$, so $R_1=0$, and with $R_2=1$ and $R_3=1/8$ the cardinality $2$
is also a strict local maximum. So $(R_m-R_{m-1})(R_{m+1}-R_m)<0$ for every $m\ge2$. The probabilities themselves behave
differently: $\delta_2=1>\delta_3=1/4>\delta_4=1/7$.

\subsection{The least prime factor}
\label{sec:least-prime}

For a prime $p$ let $\mathcal M_p=\{m\ge2:P^-(m)=p\}$, and let $g(u)=(1-1/u)\log u$ for real
$u\ge2$, with the natural logarithm.

\begin{theorem}\label{thm:least-prime}
For $m\ge2$, put $p=P^-(m)$, $h=\sum_{q\mid m}\alpha_q$, and
\[
 x=p^{-m(1-1/p)},\qquad \eta=2^{-m/(2p)},\qquad
 T_p(m)=\frac{x}{1-x}=\frac1{p^{m-m/p}-1}.
\]
Then
\begin{equation}\label{eq:least-prime-error}
 0\le\frac{R_m}{T_p(m)}-1
 \le\frac{(h-1)\eta}{1-(h-1)x\eta}
 \le\min\left\{\frac47,\,2(h-1)\eta\right\},
\end{equation}
and the first inequality is an equality if and only if $m$ is prime. In particular
$R_m\le(11/7)T_p(m)$, with equality at $m=4$. Uniformly as $m\to\infty$,
\begin{equation}\label{eq:least-prime-asymptotic}
 R_m
 =p^{-m(1-1/p)}\left(1+O\!\left(\log m\,2^{-\sqrt m/2}\right)\right).
\end{equation}
\end{theorem}
\begin{proof}
The last gap at $p$ gives the main term. Every other gap either
lies deeper in the same prime power or belongs to a larger prime.
We compare these two kinds of weights separately before summing them.
Write $j=\alpha_q-i+1$ for $(q,i)\in J$, so that $m-d_{q,i}=m(1-q^{-j})$, and put
$a_{q,j}=q^{-m(1-q^{-j})}$. Then $t_{q,i}=a_{q,j}/(1-a_{q,j})$, and the term with
$(q,j)=(p,1)$ is $x/(1-x)=T_p(m)$. If $m$ is prime, this is the only term and
$L_m=U_m=T_p(m)$.

For $q=p$ and $j\ge2$, we have
$\log(x/a_{q,j})\ge m(1-1/p)(\log p)/p\ge m(\log2)/(2p)$.
For $q>p$, the inequality $g'(u)>1/(u+1)$ for $u\ge2$ gives
\[
 g(q)-g(p)\ge\log((p+2)/(p+1))\ge1/(p+2)\ge(\log2)/(2p).
\]
Thus every secondary term is bounded by $x\eta$. Set $z=(h-1)\eta$.
For composite $m$ we have $m\ge p^h$, hence
$z\le(h-1)2^{-2^{h-2}}\le1/2$. The last expression is $1/2$ at
$h=2,3$ and then decreases. Also $x\le1/4$. Since the sum of the
secondary terms is at most $xz$ and a product of factors $1-a$
with $0\le a\le1$ is at least one minus the sum of the $a$'s,
\[
 \frac{U_m}{T_p(m)}-1
 =\frac{\prod_{(q,j)\ne(p,1)}(1-a_{q,j})^{-1}-1}{x}
 \le\frac{z}{1-xz}\le\min\{4/7,2z\}.
\]

Together with Theorem~\ref{thm:bounds} this proves \eqref{eq:least-prime-error}, and for
composite $m$ the other terms of $L_m$ make the first inequality strict. For $m=4$ we have
$R_4=11/21$ and $T_2(4)=1/3$. Finally, for composite $m$ we have $p\le\sqrt m$
and $h\le\log_2m$, so $2(h-1)\eta\le2\log_2m\,2^{-\sqrt m/2}$. Since $x\le2^{-m/2}$, we have
$T_p(m)=x(1+O(2^{-m/2}))$, and this gives \eqref{eq:least-prime-asymptotic} for composite
$m$; for prime $m$ it follows from $R_m=T_p(m)$.
\end{proof}

\begin{corollary}\label{cor:monotone}
If $2\le m<n$ and $P^-(n)\ge P^-(m)$, then
\[
 R_n<\frac{11}{14}R_m.
\]
So $R_n>R_m$ with $n>m$ is only possible if $P^-(n)<P^-(m)$.
\end{corollary}
\begin{proof}
Put $p=P^-(m)$, $q=P^-(n)$ and $D=ng(q)-mg(p)$.
Since $g$ increases, $D\ge(n-m)g(p)$. This is at least $\log 2$
when $n-m\ge2$. For consecutive integers the hypothesis forces
$m$ even and $q\ge3$, giving $D\ge g(q)\ge g(3)>\log 2$.
Hence $T_q(n)/T_p(m)<e^{-D}\le1/2$, and Theorem~\ref{thm:least-prime} gives
$R_n\le(11/7)T_q(n)<(11/14)T_p(m)\le(11/14)R_m$.
\end{proof}

For odd cardinalities the two ways in which a second weight can
arise are both more costly. The smallest possible repeated prime
is three, and distinct odd primes are at least two apart.

\begin{corollary}\label{cor:odd-envelope}
For odd $m\ge3$ and $p=P^-(m)$,
\[
 T_p(m)\le R_m\le\frac{7289}{6560}T_p(m).
\]
The upper constant is best possible, with equality at $m=9$.
\end{corollary}
\begin{proof}
The prime case follows from Theorem~\ref{thm:least-prime}.
For odd composite $m$ keep $x,h,a_{q,j}$ from its proof and put
$\eta_*=3^{-2m/(3p)}$. We claim that $a_{q,j}\le x\eta_*$
whenever $(q,j)\ne(p,1)$. For $q=p$ and $j\ge2$,
\[
 \log(x/a_{p,j})\ge (m/p)(1-1/p)\log p\ge(2m/(3p))\log3.
\]
For $q>p$ use $q\ge p+2$ and $g'(u)>1/(u+1)$ to get
\[
 g(q)-g(p)\ge\log\frac{p+3}{p+1}
 \ge\frac2{p+3}\ge\frac1p>\frac{2\log3}{3p}.
\]
Since $m\ge p^h$ and $p\ge3$,
$z_*=(h-1)\eta_*\le(h-1)3^{-2\cdot3^{h-2}}\le1/9$.
The last expression starts at $1/9$ when $h=2$ and decreases
by a factor of at least $81/2$ at each step. Also $x\le3^{-6}$.
The product estimate in the proof of Theorem~\ref{thm:least-prime}
now gives
\[
 0\le\frac{R_m}{T_p(m)}-1
 \le\frac{z_*}{1-xz_*}\le\frac{1/9}{1-3^{-8}}=\frac{729}{6560}.
\]
The value $R_9=7289/4775680$ from Section~\ref{sec:tiles}
and $T_3(9)=1/728$ give equality.
\end{proof}
For fixed $p$, \eqref{eq:least-prime-asymptotic} gives
$\log_{10}R_m=-(1-1/p)\log_{10}(p)\,m+o(1)$ as $m\to\infty$ in $\mathcal M_p$, and
$0\le\log_{10}R_m-\log_{10}T_p(m)\le\log_{10}(11/7)\approx0.196$ for all $m\in\mathcal M_p$.

The other terms of $L_m$ and $U_m$ give a finer approximation. Put
\[
 S_m=\sum_{q\mid m}\sum_{j=1}^{\alpha_q}q^{-m(1-q^{-j})}.
\]
Each term is at most $2^{-m/2}$, and $m\ge2^h$, so
\[
 S_m\le h2^{-m/2}\le h2^{-2^{h-1}}\le1/2.
\]
Since $L_m\ge S_m$ and $U_m\le S_m/(1-S_m)$,
\begin{equation}\label{eq:prime-power-expansion}
 0\le R_m-S_m
 \le\frac{S_m^2}{1-S_m}\le2S_m^2.
\end{equation}
For example, $S_{100}=2^{-50}+2^{-75}+5^{-80}+5^{-96}$.

For composite $m$ the same argument applies to $R_m-T_p(m)$. Put $p=P^-(m)$,
$x=p^{-m(1-1/p)}$ and $s_m=S_m-x>0$. Then
\begin{equation}\label{eq:residual-bounds}
 s_m\le R_m-T_p(m)
 \le\frac{s_m}{(1-x)(1-s_m)}.
\end{equation}
Indeed, with $a_{r,j}=r^{-m(1-r^{-j})}$ and with $\sum'$ and $\prod'$ omitting $(r,j)=(p,1)$,
\[
 \begin{aligned}
 L_m-T_p(m)&=\sum{}'\frac{a_{r,j}}{1-a_{r,j}}\ge s_m,\\
 U_m-T_p(m)&=\frac{\prod'(1-a_{r,j})^{-1}-1}{1-x}
 \le\frac{s_m}{(1-x)(1-s_m)},
 \end{aligned}
\]
using $\prod'(1-a_{r,j})\ge1-s_m$. Since $x+s_m=S_m\le(\log_2m)2^{-m/2}$, uniformly as
$m\to\infty$ through composite numbers,
\begin{equation}\label{eq:residual-asymptotic}
 R_m-T_p(m)
 =s_m\left(1+O\!\left(\log m\,2^{-m/2}\right)\right).
\end{equation}
Since $a_{r,j}$ decreases in $j$, the largest term of $s_m$ is $p^{-m(1-p^{-2})}$ (if
$p^2\mid m$) or $r^{-m(1-1/r)}$ for a prime $r\ne p$ dividing $m$.

The least-prime estimate explains the slopes within each family
$\mathcal M_p$. Comparing two different slopes near an intersection
requires additional arithmetic information. In particular a uniform
relative estimate by itself need not resolve the sign of an
arbitrarily small difference. The estimates proved here supply the
probabilistic input for that comparison.
\section{Values up to 1000}
\label{sec:values}

\begin{figure}[!ht]
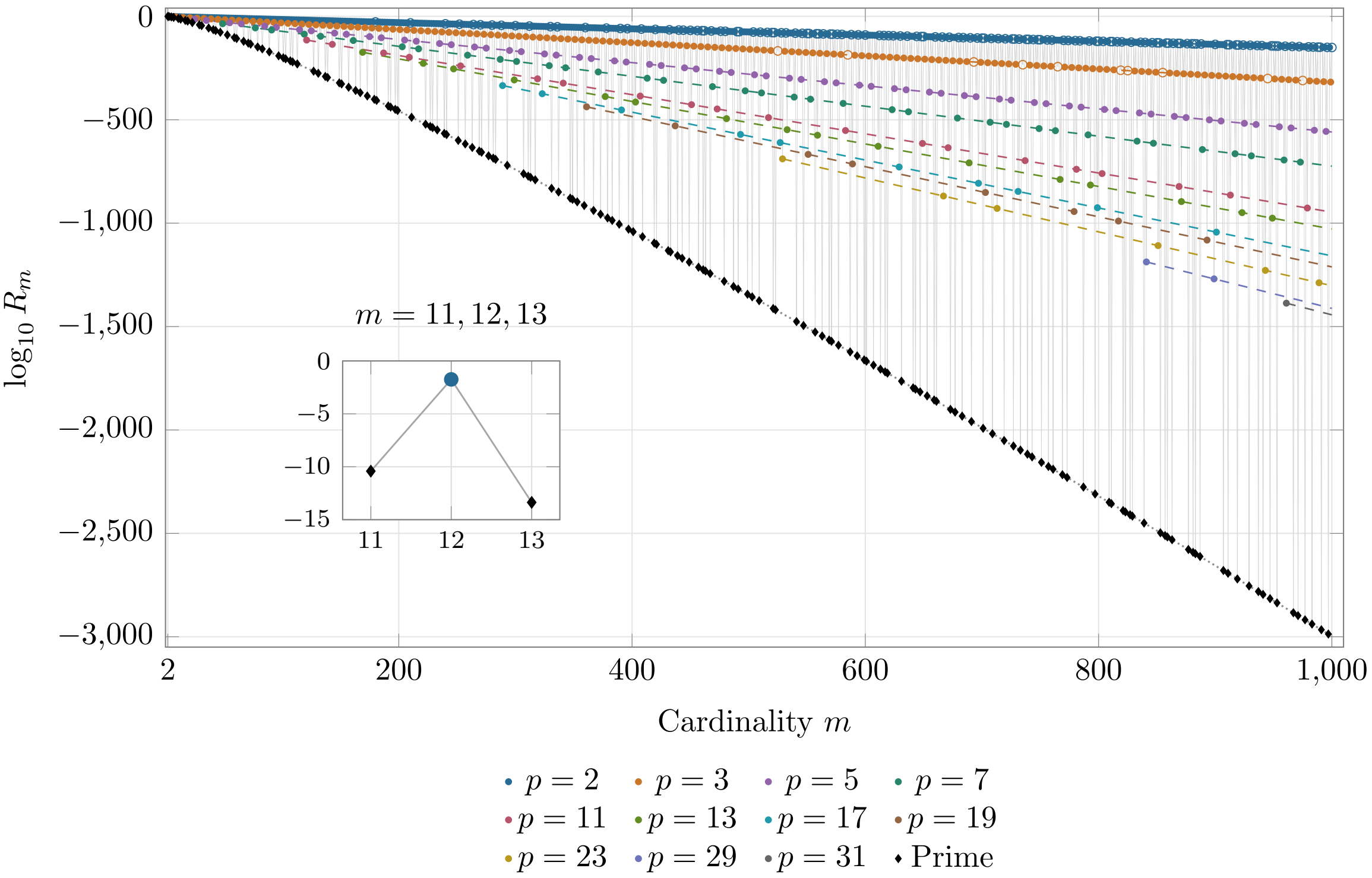

\centering


\caption{The numbers $\log_{10}R_m$ for $2\le m\le1000$. Grey segments join consecutive $m$.
Composite $m$ are coloured according to $P^-(m)$, and primes are marked by black diamonds.
The dashed curves give $\log_{10}T_p(m)$ and the dotted curve gives $\log_{10}f(m)$. Filled markers are exact values,
open markers are the midpoints $M_m$ of the bounds of Theorem~\ref{thm:bounds}.
The inset shows $m=11,12,13$.}
\label{fig:values}
\end{figure}

Figure~\ref{fig:values} shows $\log_{10}R_m$ for all $999$ cardinalities $2\le m\le1000$.
For $857$ of them, $R_m$ is stored as an exact rational number. If the computed multiplier
is $d_m/B_m=N_m/D_m$, then $R_m=(N_m-D_m)/D_m$ is formed in integer arithmetic.
The other $142$ points use the rational midpoints $M_m$ of the enclosures in
Theorem~\ref{thm:bounds}. Logarithms are evaluated numerically to obtain the plot
coordinates. For these $142$ points, the relative width satisfies
\begin{equation}
 \eta_m<\frac{23}{10^{42}}=2.3\times10^{-41},
 \label{eq:observed-width}
\end{equation}
with the maximum at $m=180$, so every midpoint has relative error below $1.15\times10^{-41}$.

The bounds alone show that
\begin{equation}
 U_{2k+1}<\min\{L_{2k},L_{2k+2}\}
 \qquad(1\le k\le499).
 \label{eq:finite-order}
\end{equation}
The $998$ comparisons give $499$ odd troughs, of which $167$ are prime and $332$
are composite, together with peaks at the even indices from $4$ to $998$.
The composite points are grouped by their least prime factor. The composite members
of $\mathcal M_p$ begin at $p^2$, so the range through $1000$ includes the layers
through $p=31$, starting at $961$.
At prime $m$ we have $R_m=f(m)$. For composite $m$, $T_{P^-(m)}(m)>f(m)$ because $g$ is increasing.

In the inset, normalization by $B_m$ changes the ordering from
$\delta_{11}>\delta_{12}>\delta_{13}$ to $R_{12}>R_{11}>R_{13}$.

\clearpage
\begin{figure}[!ht]
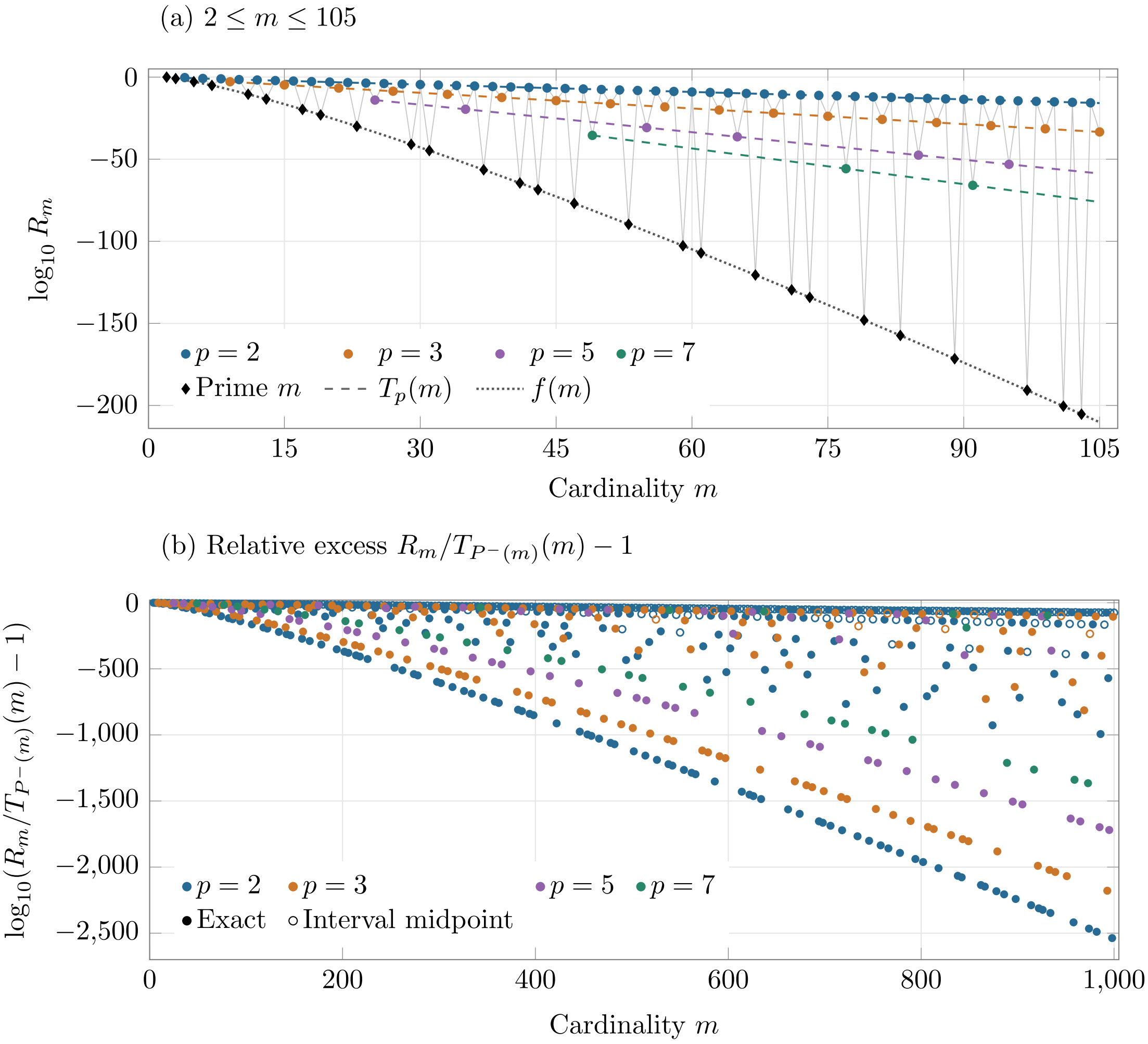

\centering
\begingroup
\setlength{\parskip}{0pt}
\definecolor{DetailLayer2}{HTML}{276B94}
\definecolor{DetailLayer3}{HTML}{CB7629}
\definecolor{DetailLayer5}{HTML}{9262AA}
\definecolor{DetailLayer7}{HTML}{28866A}

\endgroup

\caption{(a) The numbers $\log_{10}R_m$ for $m\le105$. Composite $m$ are coloured according to
$P^-(m)\in\{2,3,5,7\}$. The dashed curves give $\log_{10}T_p(m)$, and the primes lie on
the dotted curve $\log_{10}f(m)$.
(b) $\log_{10}\!\bigl(R_m/T_{P^-(m)}(m)-1\bigr)$ for composite $m\le1000$ with $P^-(m)\le7$.
Filled points are exact values, open points use the midpoints of the bounds. Primes are omitted,
since their excess is zero.}
\label{fig:detail}
\end{figure}

Figure~\ref{fig:detail}(a) shows $m\le105$. In this range the
composite numbers have least prime divisor $2,3,5$ or $7$.
For a prime $q$ let $Q_q$ be the product of primes below $q$.
The number of composite members of $\mathcal M_q$ up to $X$ is
\begin{equation}\label{eq:Mq-count}
 \mathcal N_q(X)=\sum_{d\mid Q_q}\mu(d)
        \left\lfloor\frac{X}{qd}\right\rfloor-\mathbf1_{\{X\ge q\}},
\end{equation}
where $\mu$ is the M\"obius function. This counts multiples of $q$
coprime to $Q_q$ and removes $q$ itself. Direct factorization gives
the same table.
\begin{center}
\begin{tabular}{l*{11}{r}}
\toprule
$p$ & 2 & 3 & 5 & 7 & 11 & 13 & 17 & 19 & 23 & 29 & 31\\
\midrule
$\mathcal N_p(105)$ & 51 & 17 & 6 & 3 & 0 & 0 & 0 & 0 & 0 & 0 & 0\\
$\mathcal N_p(1000)$ & 499 & 166 & 66 & 37 & 20 & 16 & 10 & 8 & 6 & 2 & 1\\
\bottomrule
\end{tabular}
\end{center}
There are $27$ primes up to $105$ and $168$ up to $1000$.

For each prime $p\le31$, the maximum of the relative excess $R_m/T_p(m)-1$ on
$\mathcal M_p\cap[2,1000]$ occurs at $m=p^2$, except for $p=17$ and $p=29$,
where it occurs at $323=17\cdot19$ and $899=29\cdot31$, respectively.
Each maximum is certified by comparing its lower bound $L_m/T_p(m)-1$ with
the upper bounds $U_n/T_p(n)-1$ at the other indices in the same set.
The plotted differences are formed in rational arithmetic before taking logarithms. For the $142$ values of $m$ without an exact value, the relative width
$(U_m-L_m)/(L_m-T_{P^-(m)}(m))$ of the bounds after this subtraction is below $10^{-27}$, with
the maximum again at $m=180$.

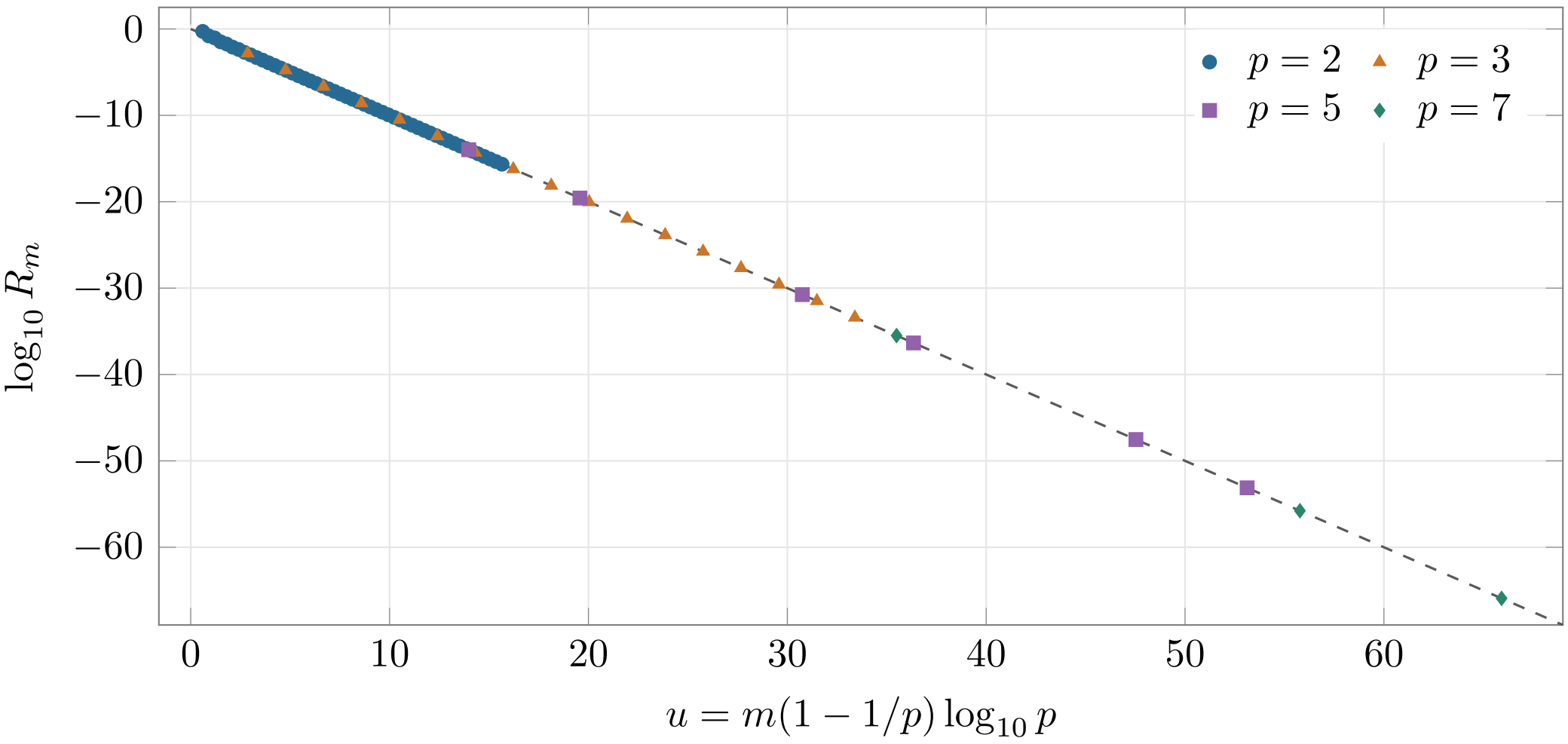
\begin{figure}[!ht]
\centering
\begingroup
\definecolor{RescaledLayer2}{HTML}{276B94}
\definecolor{RescaledLayer3}{HTML}{CB7629}
\definecolor{RescaledLayer5}{HTML}{9262AA}
\definecolor{RescaledLayer7}{HTML}{28866A}
\begin{tikzpicture}
\begin{axis}[
width=13.9cm,height=7cm,xmin=-1.6,xmax=69,ymin=-69,ymax=2.5,
xlabel={$u=m(1-1/p)\log_{10}p$},ylabel={$\log_{10}R_m$},
xtick={0,10,20,30,40,50,60},ytick={0,-10,-20,-30,-40,-50,-60},
tick label style={font=\small},label style={font=\small},
grid=major,grid style={black!10},axis line style={black!50},
legend style={at={(.975,.965)},anchor=north east,draw=none,fill=white,
font=\small,cells={anchor=west},inner sep=2pt,column sep=6pt},
legend columns=2]
\addplot[black!65,dashed,line width=.6pt,forget plot] coordinates {(0,0)(69,-69)};
\addplot[only marks,mark=*,mark size=1.65pt,color=RescaledLayer2] coordinates {
(0.60205999132796239,-0.28082660957569423)
(0.90308998699194359,-0.80627062341637814)
(1.20411998265592478,-1.03559821987264926)
(1.50514997831990598,-1.49132695320854480)
(1.80617997398388717,-1.74438625870683865)
(2.10720996964786837,-2.10380371696621141)
(2.40823996531184956,-2.37072628943994449)
(2.70926996097583076,-2.70799825414165857)
(3.01029995663981195,-2.99651126769378813)
(3.31132995230379315,-3.31111784266250566)
(3.61235994796777434,-3.60464551561334908)
(3.91338994363175554,-3.91333692593262319)
(4.21441993929573673,-4.21101368899849306)
(4.51544993495971793,-4.51543259988137580)
(4.81647993062369912,-4.81463494741253141)
(5.11750992628768032,-5.11750661287109544)
(5.41853992195166151,-5.41769045872915953)
(5.71956991761564271,-5.71956908926386643)
(6.02059991327962390,-6.02016234986797652)
(6.32162990894360510,-6.32162966204336296)
(6.62265990460758629,-6.62244779496627414)
(6.92368990027156749,-6.92368984849962776)
(7.22471989593554869,-7.22461198680228528)
(7.52574989159952988,-7.52574987865654553)
(7.82677988726351108,-7.82672686956437863)
(8.12780988292749227,-8.12780987930339037)
(8.42883987859147347,-8.42881316347588421)
(8.72986987425545466,-8.72986987344651815)
(9.03089986991943586,-9.03088661606306199)
(9.33192986558341705,-9.33192986538118292)
(9.63295986124739825,-9.63295320627883494)
(9.93398985691137944,-9.93398985685703266)
(10.23501985257536064,-10.23501653915877576)
(10.53604984823934183,-10.53604984822670220)
(10.83707984390332303,-10.83707818396208269)
(11.13810983956730422,-11.13810983956414431)
(11.43913983523128542,-11.43913900687950914)
(11.74016983089526661,-11.74016983089443968)
(12.04119982655924781,-12.04119941196644968)
(12.34222982222322900,-12.34222982222303151)
(12.64325981788721020,-12.64325961079941060)
(12.94428981355119139,-12.94428981355114202)
(13.24531980921517259,-13.24531970562072844)
(13.54634980487915378,-13.54634980487914108)
(13.84737980054313498,-13.84737974877119525)
(14.14840979620711618,-14.14840979620711309)
(14.44943979187109737,-14.44943976597869733)
(14.75046978753507857,-14.75046978753507779)
(15.05149978319905976,-15.05149977025607541)
(15.35252977886304096,-15.35252977886304076)
(15.65355977452702215,-15.65355976805474005)
};
\addlegendentry{$p=2$}
\addplot[only marks,mark=triangle*,mark size=1.65pt,color=RescaledLayer3] coordinates {
(2.86272752831797462,-2.81636726846010954)
(4.77121254719662437,-4.77110016619938882)
(6.67969756607527412,-6.67969747399946964)
(8.58818258495392387,-8.58752115439971568)
(10.49666760383257362,-10.49666760381873424)
(12.40515262271122337,-12.40515262271105251)
(14.31363764158987312,-14.31363028683081717)
(16.22212266046852287,-16.22212266046852284)
(18.13060767934717262,-18.13060767934717262)
(20.03909269822582237,-20.03909260742564438)
(21.94757771710447212,-21.94757771710447212)
(23.85606273598312186,-23.85606273598312186)
(25.76454775486177161,-25.76454775373907308)
(27.67303277374042136,-27.67303277374042136)
(29.58151779261907111,-29.58151779261907111)
(31.49000281149772086,-31.49000281148388148)
(33.39848783037637061,-33.39848783037637061)
};
\addlegendentry{$p=3$}
\addplot[only marks,mark=square*,mark size=1.65pt,color=RescaledLayer5] coordinates {
(13.97940008672037610,-13.97870577085401708)
(19.57116012140852653,-19.57115940360948617)
(30.75468019078482741,-30.75468019078482741)
(36.34644022547297785,-36.34644022547297785)
(47.52996029484927873,-47.52996029484927873)
(53.12172032953742916,-53.12172032953742916)
};
\addlegendentry{$p=5$}
\addplot[only marks,mark=diamond*,mark size=1.65pt,color=RescaledLayer7] coordinates {
(35.49411768059878689,-35.49411398917228779)
(55.77647064094095083,-55.77647064094095082)
(65.91764712111203280,-65.91764712111203280)
};
\addlegendentry{$p=7$}
\end{axis}
\end{tikzpicture}
\endgroup
\caption{Exact values of $\log_{10}R_m$ for the 77 composite cardinalities $m\le105$
on the rescaled horizontal axis. The dashed line is the common asymptote $y=-u$.}
\label{fig:rescaled-layers}
\end{figure}

Figure~\ref{fig:rescaled-layers} replots the composite points of Figure~\ref{fig:detail}(a)
against $u=m(1-1/p)\log_{10}p$, where $p=P^-(m)$. Taking base-$10$ logarithms in
\eqref{eq:least-prime-asymptotic} gives $\log_{10}R_m=-u+o(1)$ uniformly as $m\to\infty$.

\paragraph{An enclosure for 900 points.}\label{sec:nine-hundred}
The count of $30$-element sets modulo $900$ in
Section~\ref{sec:thirty-example} also helps us estimate the tiling
probability for sets of \emph{size} $900=2^2\cdot3^2\cdot5^2$.
By Theorem~\ref{thm:characterization}, $\delta_{900}=d_{900}$. The
bounds in Theorem~\ref{thm:bounds} give the first $339$ significant
digits of $d_{900}$. Evaluating just $86$ terms of
\eqref{eq:spectral-series} gives more than a thousand.

Write $d_{900}/B_{900}=\sum_{\boldsymbol g}a(\boldsymbol g)$,
where $a(\boldsymbol g)=C_{900}((p^{g_{p,i}}))\prod_{p,i}p^{-900g_{p,i}}$.
By Lemma~\ref{lem:count},
\[
 0\le a(\boldsymbol g)\le w(\boldsymbol g)^{-1},\qquad
 w(\boldsymbol g)=\prod_{p,i}p^{(900-d_{p,i})g_{p,i}}.
\]
We retain the vectors in $\mathcal G=\{\boldsymbol g:w(\boldsymbol g)\le10^{1000}\}$.
The bound on each omitted term is small, but we need their sum.
Since $\sum_{\boldsymbol g}w(\boldsymbol g)^{-1}=1+U_{900}$, we have
$d^-\le d_{900}\le d^+$ with
\[
 d^-=B_{900}\sum_{\boldsymbol g\in\mathcal G}a(\boldsymbol g),\qquad
 d^+=d^-+B_{900}\left(1+U_{900}
           -\sum_{\boldsymbol g\in\mathcal G}w(\boldsymbol g)^{-1}\right).
\]

Most of these counts reduce to two primes. If the first gap in
direction $p$ is zero, labels with distinct first $p$-digits are
automatically separated. The $p$ slices are independent, and
each has the compatibility conditions for $m/p$ with that first
level deleted. Thus the count is the $p$th power of the smaller count.

After all leading zero gaps are removed, $84$ of the $86$ vectors
in $\mathcal G$ leave at most two primes. The recurrence
in \cite[Section~3.2]{CompanionI} and its boundary values suffice here.

The two remaining counts follow from
Proposition~\ref{prop:three-primes}. Listing the alphabet sizes in
increasing order of prime and then of level, we obtain
\[
\begin{aligned}
 C_{900}(1,2,1,3,1,5)&=C_{30}(2,3,5)^{30}=336963600^{30},\\
 C_{900}(2,1,1,3,1,5)&=C_{60}(2,1,3,5)^{15}=13271992995600^{15}.
\end{aligned}
\]
In the second line the zero gap \emph{after} the first binary
level stays in the smaller problem.

The rational endpoints satisfy
\[
 d^+-d^-<5.537\times10^{-1396},\qquad
 \lfloor10^{1395}d^-\rfloor=\lfloor10^{1395}d^+\rfloor.
\]
Hence their decimal expansions agree through the first $1007$
significant digits. To twenty significant digits,
\[
 d_{900}\approx1.0261661591641259905\times10^{-389},\qquad
 R_{900}\approx3.4395525670743494409\times10^{-136}.
\]
The script \texttt{check\_900.py} verifies the endpoints in the
supplement. We keep the original midpoint $M_{900}$ in
Figure~\ref{fig:values} for consistency with the other interval estimates.

\section{Further questions}
The graph formula \eqref{eq:graph-probability} has very many terms, and the recursion of
Section~\ref{sec:recursion} has to keep the partitions themselves, because block sizes
alone do not determine which completions are compatible. A faster algorithm would group
families of partitions, or the histories of Theorem~\ref{thm:haar}, into classes whose members
have the same compatible completions with the same weights. Appendix~\ref{app:three-primes}
does this for $m=qrp^h$. Can the same method handle $m=p^2q^2r^2$
for distinct primes $p,q,r$? Even for $m=900$, can one compute the reduced
fraction for $d_m$ without expanding the full counting polynomial?

The second-order profile of Theorem~\ref{thm:allwindows}
is a continuous function of a Haar-distributed point of $K_m$.
Does the resulting distribution have atoms? Can one describe its
support from the factorization of $m$? Already for one prime the
contributions from different levels are dependent because they
read nested prefixes of the same endpoint.

For $900$ we truncated \eqref{eq:spectral-series} by the size of
a bound on each summand. A different truncation groups the terms
by the number of nonempty gaps. Keeping just one nonempty gap
at a time gives $L_m$ for the correction. Can one bound
the relative error after truncating this sum at a prescribed
number of gaps, sharply enough to certify the next correction
uniformly in the number of prime divisors?

\appendix
\section{A recurrence for \texorpdfstring{$m=qrp^h$}{m=qrp to the h}}
\label{app:three-primes}
Let $p,q,r$ be distinct primes, $h\ge1$ and $m=qrp^h$. The directions $q$ and $r$ have one
selected level each, and the direction $p$ has $h$ of them. We write $P=X_{q,1}$ and
$Q=X_{r,1}$ for the gap variables in the directions $q$ and $r$, and $X_\ell=X_{p,\ell}$
($1\le\ell\le h$) for those in the direction $p$. The recurrence below works with $qr+3$ types
of classes of tables. We used it for the examples with three distinct prime factors listed in
Appendix~\ref{app:computations}.

\subsection{Tables and closed classes}
In this appendix $[k]=\{0,\ldots,k-1\}$. A \emph{table} consists of $qr$ points, indexed by
their selected digits $(i,j)\in[q]\times[r]$, and parent functions $u:[r]\to[P]$ and
$v:[q]\to[Q]$; the point $(i,j)$ has parent pair $(u(j),v(i))$. Let
$\Omega_0=[q]^{[P]}\times[r]^{[Q]}$, with coordinates $(\xi_a,\eta_b)$. In the table
$A=(u,v)$ the \emph{box} of the point $(i,j)$ is
\[
 E^A_{ij}=\{\xi_{u(j)}=i,\ \eta_{v(i)}=j\},
\]
and $A$ is \emph{complete} if its boxes are pairwise disjoint.

A table is complete if and only if $u$ or $v$ is constant. Indeed, two points that differ
only in the $q$ digit force the $q$ parent to depend only on $j$, and in the same way for $r$.
If both functions are nonconstant, choose $j,j'$ with $u(j)\ne u(j')$ and $i,i'$ with
$v(i)\ne v(i')$; then the boxes of $(i,j)$ and $(i',j')$ have no conflicting coordinate. If one
of the functions is constant, any two distinct boxes are disjoint. Let $\mathcal A$ be the set
of complete tables. Its elements are
\[
 U(a,f):\ (u,v)=(a,f),\qquad
 V(b,g):\ (u,v)=(g,b),
\]
and
\[
 T:=|\mathcal A|=PQ^q+QP^r-PQ;
\]
a constant table $(a,b)$ has both forms and is counted once. For $A\in\mathcal A$ the boxes
form a partition
\[
 \mathcal B(A)=\{E^A_{ij}:i\in[q],\ j\in[r]\}
\]
of $\Omega_0$.

Consider a $2\times3$ table, with $P,Q\ge2$. Start with the
constant table $(a,b)$. In a second table $U(a,f)$ change only
$f(0)$ from $b$. In row zero the two tables read different
$\eta$ coordinates. Every box of that row in one table intersects
every box of the row in the other. In row one the boxes still
agree. A change to $g(0)$ alone in $V(b,g)$ has the analogous
effect on column zero. Here are the common coarsenings obtained
by making one change or admitting both new tables.
\[
 \begin{array}{c|ccc}
 U_1&0&1&2\\\hline
 0&A&A&A\\
 1&B&C&D
 \end{array}
 \qquad
 \begin{array}{c|ccc}
 V_1&0&1&2\\\hline
 0&A&B&C\\
 1&A&D&E
 \end{array}
 \qquad
 \begin{array}{c|ccc}
 M_{1,1}&0&1&2\\\hline
 0&A&A&A\\
 1&A&B&C
 \end{array}
\]
Equal letters within each array denote one region. In the last
array the row and column share a cell, so their union forms one
region. A choice required to be constant on every partition now
needs just three values. This is the information retained by the
recurrence.
We order partitions by refinement: $\Pi\le\Pi^{\prime}$ means that every block of $\Pi$
is contained in a block of $\Pi^{\prime}$.
For a nonempty set $\mathcal F\subseteq\mathcal A$ let
$\mathcal J_0(\mathcal F)=\bigvee_{A\in\mathcal F}\mathcal B(A)$ be the finest partition of
$\Omega_0$ that is coarser than every $\mathcal B(A)$ with $A\in\mathcal F$, and put
\[
 \operatorname{cl}(\mathcal F)
 =\{A\in\mathcal A:\mathcal B(A)\le\mathcal J_0(\mathcal F)\}.
\]
Adding the tables of $\operatorname{cl}(\mathcal F)$ to $\mathcal F$ does not change the join,
so $\operatorname{cl}$ is a closure operation. Its nonempty fixed sets are the \emph{closed
classes}, and for a closed class $E$ we write $c(E)=|\mathcal J_0(E)|$ for the number of
regions of its join. In particular, the entries of a nonempty tuple of tables lie in a unique
smallest closed class, which has the same join and the same number of regions as the tuple.

The boxes of two tables $A,B\in\mathcal A$ with the same index $(i,j)$ always intersect, so
the join of $\mathcal B(A)$ and $\mathcal B(B)$ induces a partition $\kappa(A,B)$ of
$[q]\times[r]$. For $R\subseteq[q]$ and $C\subseteq[r]$ let $\rho(R,C)$ be the finest
partition of $[q]\times[r]$ in which each row $\{i\}\times[r]$ with $i\in R$ and each column
$[q]\times\{j\}$ with $j\in C$ lies in one block, and let $\top$ be the partition with one
block. Comparing the coordinates of the boxes gives
\begin{align}
 \kappa(U(a,f),U(a',f'))
 &=\begin{cases}
 \rho(\{i:f(i)\ne f'(i)\},\varnothing),&a=a',\\
 \rho(\varnothing,[r]),&a\ne a',\ f=f'\equiv b,\\
 \top,&\text{otherwise},
 \end{cases}\label{eq:pair-uu}\\
 \kappa(U(a,f),V(b,g))
 &=\rho(\{i:f(i)\ne b\},\{j:g(j)\ne a\}),
 \label{eq:pair-uv}
\end{align}
and the rule for two tables of the form $V(b,g)$ is the transpose of \eqref{eq:pair-uu}.
In \eqref{eq:pair-uu} with $a\ne a'$, any pair of unequal $r$-parents connects all columns,
and the columns stay separate only when $f=f'\equiv b$. In \eqref{eq:pair-uv} the cells that
are not merged with other cells are those of $\{i:f(i)=b\}\times\{j:g(j)=a\}$, and the other
cells are merged along the rows and columns shown. A join of partitions of the form
$\rho(R,C)$ is again of this form, if all $\rho(R,C)$ with one block are identified with $\top$.

Assume first that $P,Q\ge2$. A class of type $U_s$ consists of the tables $U(a,f)$ with a
fixed $a$, where $f$ is arbitrary on a given set $R$ of $s$ rows and has fixed values outside
$R$; the type $V_t$ is defined in the same way with the roles of rows and columns exchanged.
For nonempty proper subsets $R\subset[q]$ and $C\subset[r]$ of sizes $s$ and $t$, a class of
type $M_{s,t}$ is
\[
 \{U(a,f):f=b\text{ on }[q]\setminus R\}
 \ \cup\
 \{V(b,g):g=a\text{ on }[r]\setminus C\},
\]
and its two parts have only the constant table $(a,b)$ in common. We write $S$ for the type of
a class with one table and $A$ for the type of $\mathcal A$ itself. The types, the number $b_i$
of tables in a class of type $i$, and its number $c_i$ of regions are:
\begin{center}
\begin{tabular}{@{}llll@{}}
\toprule
Type & Range & Size $b_i$ & Regions $c_i$\\
\midrule
$S$ & & $1$ & $qr$\\
$U_s$ & $1\le s\le q$ & $Q^s$ & $qr-(r-1)s$\\
$V_t$ & $1\le t\le r$ & $P^t$ & $qr-(q-1)t$\\
$M_{s,t}$ & $1\le s<q,\ 1\le t<r$
 & $Q^s+P^t-1$ & $1+(q-s)(r-t)$\\
$A$ & & $T$ & $1$\\
\bottomrule
\end{tabular}
\end{center}

\begin{lemma}\label{lem:closed-classes}
Every nonempty closed class has exactly one of the types in the table.
\end{lemma}
\begin{proof}
Let $E$ be a nonempty closed class and choose $A_0=(u_0,v_0)\in E$.
The join $\mathcal J_0(E)$ induces a partition $\pi$ of the grid of $A_0$.
It is the join of the partitions $\kappa(A_0,A)$ for $A\in E$: an intersection
between boxes of two other tables contains a point of some box of $A_0$, and
therefore connects through that box. By \eqref{eq:pair-uu}--\eqref{eq:pair-uv},
$\pi=\rho(R,C)$ for some $R,C$.

Independence of the coordinates in $\Omega_0$ gives
\[
 E^A_{ij}=E^{A_0}_{ij}
 \quad\Longleftrightarrow\quad
 u(j)=u_0(j)\ \text{and}\ v(i)=v_0(i).
\]
If $\pi$ is discrete, every table refining $\mathcal J_0(E)$ has the same
labelled boxes as $A_0$, since corresponding boxes intersect and all boxes
have cardinality $|\Omega_0|/(qr)$. Hence $E=\{A_0\}$, of type $S$. If $\pi=\top$,
every table refines the join, so $E=\mathcal A$.

Suppose $\pi=\rho(R,\varnothing)$ with $R\ne\varnothing$.
A nonconstant reference table $V(b,g_0)$ would, by the pair formulas,
merge a column or the whole grid with any different table. Thus
$A_0=U(a,f_0)$ for some $a,f_0$. The same formulas show that a table refines
$\mathcal J_0(E)$ exactly when it is $U(a,f)$ with $f=f_0$ outside $R$:
changing $a$ or using a nonconstant $V$ table merges a column, whereas
changing $f(i)$ merges row $i$. Closedness gives a class of type $U_{|R|}$.
Interchanging rows and columns gives type $V_{|C|}$ for a nontrivial column
partition.

Now suppose $\pi=\rho(R,C)\ne\top$ is mixed. Both $R$ and $C$ are
nonempty and proper. Put $R^c=[q]\setminus R$ and $C^c=[r]\setminus C$.
The grid partition has the singleton cells $R^c\times C^c$ and one other
region. A table refining the join must have the same boxes as $A_0$ on
this rectangle, by the intersection and equal-size argument above.
Conversely, a complete table with those boxes has every remaining box in
the complementary region. Consequently
\[
 E=\{(u,v)\in\mathcal A:
       u|_{C^c}=u_0|_{C^c},\ v|_{R^c}=v_0|_{R^c}\}.
\]
If $v_0|_{R^c}$ were nonconstant, every member would have the form $U(a,f)$,
with the same $a$ because $C^c\ne\varnothing$. Formula~\eqref{eq:pair-uu}
would then make their join a row partition, contradicting the mixed case.
The transpose excludes a nonconstant $u_0|_{C^c}$. Write these two constant
restrictions as $b$ and $a$, respectively. The displayed description of
$E$ is then precisely the defining union for $M_{|R|,|C|}$.

Every listed family is closed. In a $U_s$ family, $Q\ge2$ allows $f$ to
change at each free row separately, so its join merges exactly those rows.
The corresponding statement for $V_t$ uses $P\ge2$. In an $M_{s,t}$ family,
use the constant table $(a,b)$ as reference and vary each free row and
column separately; the join is exactly $\rho(R,C)$. The refinement tests
above show in each case that all tables refining this join belong to the
original family. Singletons are closed by the labelled-box equality, and
$\mathcal A$ is closed by definition. Its join is $\top$, since constant
tables with different parents merge all rows and all columns.

These cases distinguish the types. A row join with $s$ merged rows has
$qr-(r-1)s$ regions; the column case is its transpose. A mixed join has one
region in addition to its $(q-s)(r-t)$ singleton cells. This gives the listed
values of $c_i$. Counting the free parent values gives $b_i$, with the
constant table counted once in the mixed case.
\end{proof}

\subsection{The recurrence}
For types $i$ and $j$ let $a_{j,i}$ be the number of closed classes of type $j$ contained in a
given class of type $i$, so that $a_{i,i}=1$. The other nonzero values are:
\begin{center}\small
\renewcommand{\arraystretch}{1.15}
\begin{tabular}{@{}llll@{}}
\toprule
$j$ & $i$ & $a_{j,i}$ & Range\\
\midrule
$S$ & $U_s$ & $Q^s$ &\\
$U_u$ & $U_s$ & $\binom su Q^{s-u}$ & $1\le u<s$\\
$S$ & $V_t$ & $P^t$ &\\
$V_v$ & $V_t$ & $\binom tv P^{t-v}$ & $1\le v<t$\\
$S$ & $M_{s,t}$ & $Q^s+P^t-1$ &\\
$U_u$ & $M_{s,t}$ & $\binom su Q^{s-u}$ & $1\le u\le s$\\
$V_v$ & $M_{s,t}$ & $\binom tv P^{t-v}$ & $1\le v\le t$\\
$M_{u,v}$ & $M_{s,t}$ & $\binom su\binom tv$
 & $1\le u\le s,\ 1\le v\le t,\ (u,v)\ne(s,t)$\\
$S$ & $A$ & $T$ &\\
$U_s$ & $A$ & $P\binom qs Q^{q-s}$ & $1\le s\le q$\\
$V_t$ & $A$ & $Q\binom rt P^{r-t}$ & $1\le t\le r$\\
$M_{s,t}$ & $A$ & $PQ\binom qs\binom rt$
 & $1\le s<q,\ 1\le t<r$\\
\bottomrule
\end{tabular}
\end{center}
In all other cases $a_{j,i}=0$. For example, a subclass of type $U_u$ of a class of type $U_s$
is determined by its $u$ free rows and by the values of $f$ on the other $s-u$ free rows of the
larger class. A subclass of type $M_{u,v}$ of a class of type $M_{s,t}$ is determined by its free
rows and columns, and it has the same constant table $(a,b)$; in $\mathcal A$ there are $PQ$
choices of $(a,b)$. By Lemma~\ref{lem:closed-classes} every subclass arises in this way, and it is
determined by its free rows and columns and its fixed values.

Order the types so that every type comes after the types of its proper closed subclasses:
first $S$, then $U_s$ and $V_t$ with $s$ and $t$ increasing, then $M_{s,t}$ with $s+t$
increasing, and finally $A$. Put $F_i^{(0)}=b_i$, and for $k\ge1$ define polynomials in
$P,Q,X_1,\ldots,X_k$ by
\begin{align}
 H_i^{(k)}
 &=\bigl(F_i^{(k-1)}(P,Q;X_2,\ldots,X_k)\bigr)^p
       -\sum_{j<i}a_{j,i}H_j^{(k)},\label{eq:inversion}\\
 F_i^{(k)}(P,Q;X_1,\ldots,X_k)
 &=\sum_{j\le i}a_{j,i}X_1^{c_j}H_j^{(k)}.
 \label{eq:hierarchy}
\end{align}
The same variables $P,Q,X_1,\ldots,X_k$ are used for all types.

\begin{proposition}\label{prop:three-primes}
For $m=qrp^h$, the polynomial $C_m$ of Theorem~\ref{thm:main} is
\[
 C_m(P,Q,X_1,\ldots,X_h)=F_A^{(h)}(P,Q;X_1,\ldots,X_h).
\]
\end{proposition}
\begin{proof}
Consider a canonical set. Its selected $p$-digits give each point a word $\lambda\in[p]^h$. Fix
a point of $\Omega_0$. The boxes whose part in $\Omega_0$ contains it, restricted to the
variables of the direction $p$, partition the space of these variables into sets of measure
$p^{-h}$, so there are exactly $p^h$ of them. Two boxes with the same selected word would
intersect, so each word occurs exactly once. Hence, for each $\lambda$, the parts in $\Omega_0$ of
the boxes with word $\lambda$ partition $\Omega_0$. Each has measure $1/(qr)$, so there are
$qr$ of them, and they form a complete table $A_\lambda\in\mathcal A$.

Conversely, fix complete tables $A_\lambda$, $\lambda\in[p]^h$. For $1\le\ell\le h$ and a
prefix $\sigma\in[p]^{\ell-1}$, let $c_\sigma$ be the number of regions of the join of the
tables $A_\lambda$ with $\lambda$ extending $\sigma$. The gap before the $\ell$th selected
$p$-digit must be constant on each of these regions. Indeed, two points whose boxes overlap in
$\Omega_0$ can be separated only in the direction $p$, and they must have the same parents in
this direction up to their first different selected $p$-digit. This condition is also
sufficient, because that digit then separates every overlapping pair. So the number of
choices of the gaps is
\[
 \prod_{\ell=1}^h X_\ell^{\sum_{\sigma\in[p]^{\ell-1}}c_\sigma}.
\]
Different regions may receive the same word in a gap. The selected digits and the gaps can be
read off from the set, so every choice is recovered uniquely, and the sum of these weights over
all tuples $(A_\lambda)$ is $C_m$.

Fix a closed class $E$ and split a tuple of tables in $E$ into the $p$ groups given by the
first digit of $\lambda$. The weighted sum over these groups
is $F_E^{(k-1)}(X_2,\ldots,X_k)^p$. The entries of each tuple lie in a smallest closed class
$D\subseteq E$, and the number of regions at the first level is $c(D)$. So the sum over all
tuples in $E$ is the sum, over the closed classes $D\subseteq E$, of the contributions of the
tuples whose smallest closed class is $D$. Triangular inversion over the finite set of closed
subclasses of $E$, ordered by inclusion, subtracts the contributions of the proper subclasses
and gives \eqref{eq:inversion}; the numbers $a_{j,i}$ group these subclasses by type.
Multiplying the contribution of each $D$ by $X_1^{c(D)}$ gives \eqref{eq:hierarchy}. By
induction on $k$, these sums depend on $E$ only through its type and the numbers $a_{j,i}$.

This proves the identity for all integers $P,Q\ge2$ and all positive integers $X_\ell$. Both
sides are polynomials, $C_m$ by Theorem~\ref{thm:classification}, so the identity holds for
polynomials and in particular for $P=1$ or $Q=1$. For these values the types in the table
need not be distinct classes.
\end{proof}
Expanding $F_A^{(h)}$ and applying Theorem~\ref{thm:rational} gives $d_m$. Our program
evaluates \eqref{eq:inversion}--\eqref{eq:hierarchy} with sparse polynomials with integer
coefficients; Appendix~\ref{app:computations} describes how it was checked.

\section{Computations}
\label{app:computations}
The computational supplement includes the programs and the rational data. The public repository is\\
\supplementlocation.

\par\penalty-50\relax
\begin{samepage}
\paragraph{The thirty-point value.}
For exact comparison with the output of the three-prime recurrence
we record the reduced fraction from \eqref{ex30c:probability}. The
digits of each integer continue across the line breaks.
\begingroup\small
\begin{equation}
 \delta_{30}=\frac{\begin{array}{@{}l@{}}
456588819982734337664418617856309352689338370640857048435466\\
686294620830790038531358617427801984851972838463832239551794\\
815850887561127371236192087091757415768921013508338731936135\\
623382369129775426904478952369296542219387775598535104
\end{array}}{
\begin{array}{@{}l@{}}
35439663196717771252217547160914227793790786536225795507689903\\
78083480463895350669051734832032113132777404945921863039324355\\
67957619837133248739134120346554410165271440912129814767404200\\
202439196557065763141070138694108861101475186304257700549059
\end{array}}.
 \label{eq:delta-thirty-exact}
\end{equation}
\endgroup

\end{samepage}
\paragraph{Counting and verification.}

The module \nolinkurl{counting/engine.py} evaluates the prime-power product, the two-prime
recurrence, and the closed-incidence recurrence of Appendix~\ref{app:three-primes}.
The option \texttt{--generic} in \nolinkurl{counting/generic_reference.py} evaluates
labelled histories and their joint compatibility under explicit resource limits.
The independent check
\nolinkurl{counting/verify_general_core.py} compares the partition and history formulas
at $m=4,6$.

The engine returns $H_m=d_m/B_m$, and the exported correction is formed exactly as
$R_m=H_m-1$. The table through $1000$ contains $857$ exact rational corrections and
$142$ pairs of certified bounds. The file
\nolinkurl{data/plot_data_and_validation.json} lists the $142$ interval indices
and identifies each record as exact or bounded. Integer and rational arithmetic are used for counts,
fractions and comparisons; numerical logarithms are used for plotting coordinates.
For $2\le m\le105$ we computed $d_m$ as a reduced fraction. The recursion of
Section~\ref{sec:recursion} and the formula of Section~\ref{sec:haar} apply to every
factorization of $m$. For the ten values of $m$ in this range with three distinct prime
factors, which are all of the form
\[
 m=qrp^h,\qquad p,q,r\text{ distinct primes},\qquad h\ge1,
\]
we used the faster recurrence of Appendix~\ref{app:three-primes}. The table gives the
number of nonzero monomials of $C_m$, with the variables ordered as $X_{q,1},X_{r,1}$ and then
the $h$ variables of the direction $p$.
\begin{center}
\begin{tabular}{rrrrr}
\toprule
$m$ & $(q,r)$ & $p$ & $h$ & Monomials\\
\midrule
30  & $(3,5)$  & 2 & 1 & 104\\
42  & $(3,7)$  & 2 & 1 & 175\\
60  & $(3,5)$  & 2 & 2 & 4004\\
66  & $(3,11)$ & 2 & 1 & 378\\
70  & $(5,7)$  & 2 & 1 & 351\\
78  & $(3,13)$ & 2 & 1 & 509\\
84  & $(3,7)$  & 2 & 2 & 9324\\
90  & $(2,5)$  & 3 & 2 & 11903\\
102 & $(3,17)$ & 2 & 1 & 832\\
105 & $(3,5)$  & 7 & 1 & 572\\
\bottomrule
\end{tabular}
\end{center}
Each of these polynomials was computed twice, with the ordering of
Appendix~\ref{app:three-primes} and with an optimized ordering, and \eqref{eq:rational} was
evaluated exactly and compared with the stored fractions. The identities in the examples,
including \eqref{eq:three-primes-product}, were checked by expanding the products.

For $1<d\mid30$, put $k=30/d$ and let $F_d$ count the complements in
Section~\ref{sec:thirty-example} fixed by the subgroup of order $d$. These are full
inverse images of complements in the quotient $\Z/d\Z\times\Z/k^2\Z$.
There the image of $B_S$ is the product of the first factor and a unit multiple of the
standard complement in the second. Each of the $k$ points of a complement in the
second factor can independently take any of the $d$ first coordinates. Hence
$F_d=d^kC_k((p)_{p\mid k})$, with $C_1=1$.
Every nontrivial stabilizer contains a subgroup of order $2$, $3$ or $5$, so the periodic
complements number $F_2+F_3+F_5-F_6-F_{10}-F_{15}+F_{30}=63939600$.

The script \nolinkurl{counting/verify_graph_formula.py} expands every term of
\eqref{eq:graph-polynomial} for $m=2,4,6,8,9$ and checks the resulting polynomial and $d_m$. For $m=6$ the $729$ terms add up to
$PQ^2+P^3Q-PQ$, the polynomial found with the partitions of
Section~\ref{sec:classification}. The script also checks graph component counts and
the distribution of the sets $D_e$ of Section~\ref{sec:graphs} over pairs of labels.

The script \nolinkurl{arithmetic/audit_data.py} reconstructs $L_m,U_m$ from the
factorization of every $2\le m\le1000$ and checks the $857$ stored exact values against
them. The scripts \nolinkurl{arithmetic/verify_comparisons.py} and
\nolinkurl{arithmetic/verify_fine_structure.py} check the pairwise orders and finer
residual estimates. With
rational arithmetic and using only $L_m$ and $U_m$, we checked \eqref{eq:observed-width}, the
$998$ comparisons of $R_m$ with $R_{m+1}$ in \eqref{eq:finite-order}, the bound
$U_m\le(11/7)T_{P^-(m)}(m)$, and $U_n<L_m$ for consecutive elements $m<n$ of each
$\mathcal M_p$. The layer sizes were checked both by factorization
and by \eqref{eq:Mq-count}. For composite $m$ we computed $x$, $s_m$,
$L_m$ and $U_m$ and checked \eqref{eq:residual-bounds}, the relative
width after subtracting $T_{P^-(m)}(m)$ and the positions of the largest
relative excess on $\mathcal M_{17}$ and $\mathcal M_{29}$.
The script \nolinkurl{reproduce.py} runs the reference and arithmetic checks.
Selected exact fractions can be recomputed from the counting formulas with
\nolinkurl{regeneration/check_exact.py}. The script \nolinkurl{figures/rebuild.py}
generates the plotting coordinates from the rational data, including
an additional comparison plot in the original release. The README gives the
commands, dependencies and parameter options for these routines.

\section*{Acknowledgements}
Four of us (Wenchuan Hu, Chao Wang, Erxiao Wang, and Fuhai Zhu) were classmates in the Chern Class at Nankai University. Since December 2024, we have held weekly online meetings to study integer tilings. This paper emerged from those discussions and our collaborative work with Xianyang Xu, a graduate student of Erxiao Wang in the ZJNU Tiling Studio.

OpenAI's ChatGPT and Codex were used to assist with mathematical derivations, literature searches, the development and testing of computational code. We bear full responsibility for all mathematical content in this paper.

\end{document}